\documentclass[11pt]{amsart}
\usepackage{a4wide}
\usepackage{amssymb}
\usepackage{mathrsfs}
\usepackage{enumerate}
\usepackage{esint}
\usepackage{titletoc}
\usepackage[colorlinks=true, urlcolor=red, linkcolor=red, citecolor=blue]{hyperref}
\usepackage[nameinlink]{cleveref}
\usepackage{soul}
\usepackage{xcolor}
\setstcolor{blue} 

\theoremstyle{plain}
\newtheorem{theorem}{Theorem}[section]
\newtheorem{lemma}[theorem]{Lemma}
\newtheorem{corollary}[theorem]{Corollary}
\newtheorem{proposition}[theorem]{Proposition}

\theoremstyle{definition}
\newtheorem{definition}[theorem]{Definition}

\numberwithin{equation}{section}

\DeclareMathOperator{\supp}{supp}
\DeclareMathOperator*{\osc}{osc}

\DeclareMathOperator{\dist}{dist}
\newcommand{\R}{{\mathbb{R}}}

\newcommand{\diff}{\mathop{}\!\mathrm{d}}
\makeatletter
\@namedef{subjclassname@2020}{\textup{2020} Mathematics Subject Classification}
\makeatother

\newcommand{\Tail}{\operatorname{Tail}}
\newcommand{\PV}{\operatorname{P.V.}}
\newcommand{\Wpot}{\mathbf W}

\title[Riesz gradient estimates for the fractional $p$-Laplacian]{Riesz gradient estimates and sharp Lorentz bounds
    for the fractional $p$-Laplacian}
\author{Ying Li, Chao Zhang$^*$}
\address{Ying Li\newline
    School of Mathematics, Harbin Institute of Technology, Harbin 150001, China\newline
    \texttt{lymath@hit.edu.cn}}
\address{Chao Zhang\newline
    School of Mathematics and Institute for Advanced Study in Mathematics, Harbin Institute of Technology, Harbin 150001, China
    \newline
    \texttt{czhangmath@hit.edu.cn}}
\thanks{$^*$ Corresponding author.}

\begin{document}
\begin{abstract}
	Let $n\ge2$, $p>2$ and $0<s<1$ with $\beta:=sp-p+1>0$.
	We study the fractional $p$-Laplace equation with finite
	signed measure data and zero exterior values. For solutions
	obtained as limits of approximations, we prove a pointwise
	Riesz potential estimate for the gradient. This answers an
	open question of Diening and Nowak [Ann. PDE, 2025]. It also
	gives the gradient estimate for the model case considered by
	Diening, Kim, Lee and Nowak [J. Eur. Math. Soc. (JEMS), 2025]
	in their broader question on nonlocal equations with $p$-growth.
	Using this estimate, we show that for data in
	$L^{n/\beta,q}_{\rm loc}$, the gradient is continuous when
	$q=1$ and locally exponentially integrable with power
	$(p-1)q'$ when $1<q\le\infty$, where $1/q+1/q'=1$.
	Both the Lorentz index for continuity and the exponential
	power are sharp for signed data.
\end{abstract}
\maketitle

\section{Introduction}

Let $\Omega\subset\R^n$ be a bounded open set and let
$\mu\in\mathcal M(\Omega)$ be a finite signed Radon measure,
which we extend by zero outside $\Omega$. We consider the Dirichlet problem
\begin{equation}\label{eq:main}
    \begin{cases}
        (-\Delta_p)^s u=\mu & \text{in }\Omega,\\
        u=0 & \text{in }\R^n\setminus\Omega,
    \end{cases}
\end{equation}
where
\[
(-\Delta_p)^s u(x)
:=2\,\PV\int_{\R^n}
\frac{|u(x)-u(y)|^{p-2}(u(x)-u(y))}
{|x-y|^{n+sp}}\,\diff y.
\]
Throughout the paper we assume
\begin{equation}\label{eq:gradient-parameter-range}
    n\ge2,\qquad p>2,\qquad 0<s<1,\qquad sp>p-1,
\end{equation}
and write $m:=p-1$ and $\beta:=sp-p+1\in(0,1)$.
Since a finite measure need not belong to the dual of
$W^{s,p}_0(\Omega)$, we consider solutions obtained as limits
of approximations (SOLA) in the sense of Kuusi, Mingione and
Sire~\cite{KuusiMingioneSire2015}. We impose zero exterior data
at each step of the approximation (see Definition~\ref{def:sola}).

Our aim is to establish a pointwise gradient estimate
in terms of a Riesz potential of $|\mu|$. In our previous work~\cite[Theorems~1.1 and~1.2]{LiZhang2026},
we proved that every SOLA of \eqref{eq:main} belongs to
$W^{1,m}_{\rm loc}(\Omega)$.  At each Lebesgue point $x_0$ of
$\nabla u$, we estimated $|\nabla u(x_0)|$ in terms of the
Wolff potential
\[
\Wpot_{\gamma,p}^{|\mu|}(x_0,R)
:=\int_0^R\left(\frac{|\mu|(B_t(x_0))}{t^{n-\beta}}\right)^{1/m}
\,\frac{\diff t}{t},\qquad \gamma:=\frac{\beta}{p}.
\]
For $sp>n$ we also proved Fr\'echet differentiability wherever
this potential is finite.

In this paper we sharpen the gradient estimate by taking the
power $1/m$ after integration over the radii. More precisely,
we replace the Wolff potential by
\begin{equation}\label{eq:riesz-potential}
    \big(\mathbf I_\beta^{|\mu|}(x_0,R)\big)^{1/m}
    =\left(\int_0^R
    \frac{|\mu|(B_t(x_0))}{t^{n-\beta}}\,\frac{\diff t}{t}
    \right)^{1/m}.
\end{equation}
Moreover, finiteness of the Riesz potential at $x_0$ implies
that $x_0$ is a Lebesgue point of $\nabla u$. The gradient
estimate answers the question of Diening and
Nowak~\cite[Section~1.5]{DieningNowak2025} for \eqref{eq:main}
under \eqref{eq:gradient-parameter-range}. It also covers the
model case of the more general question posed by Diening, Kim,
Lee and Nowak~\cite[Section~1.5]{DieningKimLeeNowak2025c} for
nonlocal equations with $p$-growth.

As a further consequence, we determine the sharp Lorentz
index for continuity of $\nabla u$ and the optimal power
for its exponential integrability when $\mu=f\,\diff x$
with $f\in L^{Q,q}_{\rm loc}(\Omega)$, where $Q:=n/\beta$.
For the definition of the Lorentz spaces $L^{Q,q}$,
see Section~\ref{subsec:spaces}.

\subsection{Main results}

For a measurable function $g$ we write
\[
\Tail_{m,sp}(g;x_0,r)
:=\left(r^{sp}\int_{\R^n\setminus B_r(x_0)}
\frac{|g(y)|^m}{|y-x_0|^{n+sp}}\,\diff y\right)^{1/m}
\]
and
\begin{equation}\label{eq:data-affine}
    \mathcal D_m(g;x_0,r)
    :=\frac1r\left[
    \left(\fint_{B_r(x_0)}|g|^m\,\diff x\right)^{1/m}
    +\Tail_{m,sp}(g;x_0,r)\right].
\end{equation}
Since $sp>m$, every affine function $\ell$ has finite
tail, and by \eqref{eq:sola-tail-class} so does $u-\ell$
for every SOLA $u$. With
$(u)_B:=\fint_B u\,\diff x$, we write
\[
\mathcal A_m(u;x_0,r)
:=\mathcal D_m(u-(u)_{B_r(x_0)};x_0,r),
\qquad q_\star:=\frac{nm}{n-\beta}.
\]

\begin{theorem}[Pointwise gradient estimate]\label{thm:riesz-gradient}
    Assume \eqref{eq:gradient-parameter-range} and let $u$ be a SOLA
    of \eqref{eq:main}. Then $u\in W^{1,m}_{\rm loc}(\Omega)$.
    If $B_{2R}(x_0)\Subset\Omega$ and
    $\mathbf I_\beta^{|\mu|}(x_0,2R)<\infty$, then $x_0$ is a
    Lebesgue point of $\nabla u$ and
    \begin{equation}\label{eq:riesz-gradient-bound}
        |\nabla u(x_0)|\le C\left[\mathcal A_m(u;x_0,2R)
        +\big(\mathbf I_\beta^{|\mu|}(x_0,2R)\big)^{1/m}\right],
        \qquad C=C(n,p,s).
    \end{equation}
    More precisely, with $a_*=\nabla u(x_0)$ we have
    \begin{equation}\label{eq:riesz-lebesgue}
        \lim_{r\downarrow0}\fint_{B_r(x_0)}
        |\nabla u-a_*|^k\,\diff x=0
        \qquad\text{for every }1\le k<q_\star.
    \end{equation}
    If $sp>n$, then $u$ has a continuous representative in $\Omega$
    that is Fr\'echet differentiable at every such $x_0$ with
    derivative $a_*$.
\end{theorem}

The condition $sp>n$ for Fr\'echet
differentiability is sharp even for nonnegative measures
(see Proposition~\ref{prop:riesz-spikes}).

The order $\beta$ of the Riesz potential in
\eqref{eq:riesz-gradient-bound} follows from the scaling
of \eqref{eq:main}. Indeed, the rescaling
$u_r(x):=u(x_0+rx)/r$ preserves the size of the gradient
and gives
\[
(-\Delta_p)^s u_r=\mu_r
\quad\text{in }\Omega_r:=\frac{\Omega-x_0}{r},
\qquad
\mu_r(E):=r^{\beta-n}\mu(x_0+rE)
\]
for every Borel set $E\subset\Omega_r$. In particular,
\[
|\mu_r|(B_1)
=\frac{|\mu|(B_r(x_0))}{r^{n-\beta}},
\qquad
\mathbf I_\beta^{|\mu|}(x_0,R)
=\int_0^R|\mu_r|(B_1)\,\frac{\diff r}{r}.
\]

To compare the potential term in \eqref{eq:riesz-gradient-bound}
with the Wolff potential, set
\[
D_\mu(x_0,r):=|\mu_r|(B_1)^{1/m}.
\]
By the monotonicity of $r\mapsto|\mu|(B_r(x_0))$,
\[
D_\mu(x_0,r)
\le C\int_r^{2r}D_\mu(x_0,t)\,\frac{\diff t}{t}
\le C\Wpot_{\gamma,p}^{|\mu|}(x_0,2R)
\qquad (0<r<R).
\]
Consequently,
\[
\mathbf I_\beta^{|\mu|}(x_0,R)
\le\Big(\sup_{0<r<R}D_\mu(x_0,r)\Big)^{m-1}
\Wpot_{\gamma,p}^{|\mu|}(x_0,R)
\le C\big(\Wpot_{\gamma,p}^{|\mu|}(x_0,2R)\big)^m.
\]

The improvement over the Wolff potential estimate is
strict even for data in $L^{Q,1}(B_1)$. Indeed, let
\[
f(y)=|y|^{-\beta}\big(\log(e/|y|)\big)^{-c}
\quad (0<|y|<1/2),\qquad 1<c\le m,
\]
and extend $f$ by zero. A direct calculation gives
\[
t^{1/Q}f^*(t)\asymp\big(\log(e/t)\big)^{-c},
\qquad
D_{f\,\diff x}(0,t)\asymp\big(\log(e/t)\big)^{-c/m}
\]
as $t\downarrow0$. Hence $f\in L^{Q,1}(B_1)$ and the
Riesz potential is finite at the origin, whereas the
Wolff potential diverges there.

When $\mu=f\,\diff x$, the rescaled datum
$f_r(x)=r^\beta f(x_0+rx)$ satisfies
\[
\|f_r\|_{L^{a,q}(B_1)}
=r^{\beta-n/a}\|f\|_{L^{a,q}(B_r(x_0))}
\qquad (1<a<\infty,\ 1\le q\le\infty).
\]
At the critical exponent $a=Q=n/\beta$, this rescaling
preserves the Lorentz quasi-norm for every $q$. The next
theorem shows how the regularity of $\nabla u$ depends
on the Lorentz index $q$.

\begin{theorem}[Critical Lorentz data]\label{thm:lorentz-exponential}
    Let $u$ be as in Theorem~\ref{thm:riesz-gradient}, with
    $\mu=f\,\diff x$ and $f\in L^{Q,q}_{\rm loc}(\Omega)$,
    where $Q=n/\beta$ and $1\le q\le\infty$.
    \begin{enumerate}[\rm(i)]
        \item If $q=1$, then $u$ has a representative in
        $C^1_{\rm loc}(\Omega)$.
        \item If $1<q\le\infty$ and $1/q+1/q'=1$, then for
        every compact set $K\Subset\Omega$,
        \[
            \int_K\exp\big(c_0|\nabla u|^{(p-1)q'}\big)\,\diff x<\infty
        \]
        for every $c_0>0$ when $q<\infty$ and for all sufficiently
        small $c_0>0$ when $q=\infty$.
    \end{enumerate}
    For signed data, the index $1$ in \textup{(i)} and the
    power $(p-1)q'$ in \textup{(ii)} are sharp.
\end{theorem}

Part~\textup{(i)} is the fractional analogue of the $L^{n,1}_{\rm loc}$
criterion of Kuusi and Mingione~\cite[Corollary~1.6]{KuusiMingione2013}.
For \eqref{eq:main}, we construct a Lipschitz solution that is
not differentiable at the origin, although its signed datum
belongs to $L^{Q,q}(B_1)$ for every $q>1$
(see Proposition~\ref{prop:lorentz-critical-index}).

For data in $L^{Q,q}$, $1<q\le\infty$, Mart\'inez and Spector
\cite[Corollary~1.6]{MartinezSpector2021} proved
exponential integrability of the Riesz potential with
power $q'$. In view of the power $1/(p-1)$ in
\eqref{eq:riesz-gradient-bound}, this leads to the
exponent $(p-1)q'$ in \textup{(ii)}.
We prove that this exponent is optimal for \eqref{eq:main}
by constructing, for each $1<q\le\infty$, a signed datum
in $L^{Q,q}(B_1)$ for which exponential integrability of
the gradient fails for every larger power.

In particular, when $q=Q=n/\beta$, we have $L^{Q,Q}=L^Q$
and $Q'=Q/(Q-1)=n/(n-\beta)$. Thus \textup{(ii)} yields
the sharp estimate
\[
f\in L^{n/\beta}_{\rm loc}(\Omega)
\quad\Longrightarrow\quad
\exp\left(c|\nabla u|^{\frac{n(p-1)}{n-\beta}}\right)
\in L^1_{\rm loc}(\Omega)
\qquad\text{for every }c>0.
\]
As $s\uparrow1$, the optimal exponent tends to
$n(p-1)/(n-1)$, which agrees with the exponent obtained
by Cianchi and Maz'ya
\cite[Theorem~4.6(iii)]{CianchiMazya2014}
for the local $p$-Laplacian with $L^n$ data when $2\le p<n$.

\subsection{Related results}

We briefly review some results on potential estimates and
gradient regularity for local and nonlocal equations.

Pointwise Wolff potential estimates for solutions of quasilinear
elliptic equations with measure data go back to the seminal work of
Kilpel\"ainen and Mal\'y~\cite{KilpelainenMaly1992,KilpelainenMaly1994}.
In particular, for $1<p\le n$, a nonnegative $p$-superharmonic
function is finite at a point if and only if the truncated
Wolff potential of its Riesz measure is finite there
(see \cite[Theorem~1.6]{KilpelainenMaly1994}).
Trudinger and Wang
\cite{TrudingerWang2002,TrudingerWang2009} and Korte and Kuusi
\cite{KorteKuusi2010} developed this theory further.
For equations with Orlicz growth, see
\cite{ChlebickaGiannettiZatorskaGoldstein2024,LeeLee2021}.
We refer to \cite{HeinonenKilpelainenMartio2006,
	KilpelainenKuusiTuholaKujanpaa2011,KuusiMingione2014}
for more on nonlinear potential theory.

A central question for the gradient is whether a Riesz
potential suffices. Mingione~\cite{Mingione2011} proved
Riesz potential estimates for uniformly elliptic quasilinear
equations with quadratic growth. In the degenerate case $p>2$,
Duzaar and Mingione~\cite{DuzaarMingione2010,DuzaarMingione2011}
obtained gradient estimates in terms of Wolff potentials of
order $1/p$. Kuusi and Mingione~\cite{KuusiMingione2013}
showed that even in this case a Riesz potential of order one
suffices. For the local $p$-Laplacian, the measure enters
the gradient estimate through the term
\[
\big(\mathbf I_1^{|\mu|}(x_0,R)\big)^{1/(p-1)}.
\]
This estimate gives continuity of the gradient for data in
$L^{n,1}_{\rm loc}$. For results in the singular range, see
\cite{DongZhu2022,DongZhu2024,NguyenPhuc2020,NguyenPhuc2023,
	XuZhao2026}. For systems, obstacle problems and equations
with Orlicz growth, see
\cite{Baroni2015,ByunSongYoun2023,ChlebickaKimWeidner2026,
	Scheven2012,XiongZhangMa2026}.

For nonlinear nonlocal equations, Kuusi, Mingione and
Sire~\cite{KuusiMingioneSire2015} developed the corresponding
potential theory for solutions. For $p>2-s/n$, they established
the existence of SOLA and obtained pointwise estimates in terms
of the Wolff potential $\Wpot_{s,p}^{|\mu|}$.
Nguyen, Ok and Song~\cite{NguyenOkSong2026} extended these
results to the strongly singular range $1<p\le 2-s/n$.
For applications to boundary regularity and Wiener criteria,
see \cite{KimLeeLee2023,KimLeeLee2025}.

For a class of linear nonlocal equations of order $2s>1$,
Kuusi, Nowak and Sire~\cite{KuusiNowakSire2024} estimated
the gradient pointwise by Riesz potentials of order $2s-1$.
Diening, Kim, Lee and Nowak~\cite{DieningKimLeeNowak2025c}
obtained analogous estimates for globally Lipschitz and
strongly monotone nonlinearities.
In both cases, data in $L^{n/(2s-1),1}(\Omega)$ give locally
bounded gradients (see \cite[Corollary~1.11]{KuusiNowakSire2024}
and \cite[Corollary~1.14]{DieningKimLeeNowak2025c}).
For parabolic equations, see \cite{DieningKimLeeNowak2025a}.

For $p>2$, these assumptions on the nonlinearity exclude
the fractional $p$-Laplacian, since the derivative of
$J_p(t)=|t|^{p-2}t$ vanishes at zero and is unbounded at
infinity. For this operator, Theorem~\ref{thm:riesz-gradient}
replaces the Wolff potential of order $\beta/p$ in our earlier
bound by the $m$th root of the Riesz potential of order $\beta$.
For $p=2$ we have $\beta=2s-1$.

Our proof relies on interior estimates for fractional
$p$-harmonic functions. For local boundedness, Harnack
inequalities and H\"older continuity, see
\cite{DiCastroKuusiPalatucci2014,DiCastroKuusiPalatucci2016,
	IannizzottoMosconiSquassina2016}.
For higher differentiability and H\"older estimates, see
\cite{BogeleinDuzaarLiaoMolicaBisciServadei2025,
	BrascoLindgren2017,BrascoLindgrenSchikorra2018,
	DieningKimLeeNowak2025b,Schikorra2016}.
For bounded data and $sp>p-1$, Biswas and Topp
\cite{BiswasTopp2025} proved interior Lipschitz regularity.
A significant advance was made by Giovagnoli, Jesus and
Silvestre~\cite{GiovagnoliJesusSilvestre2025}, who established
interior $C^{1,\alpha}$ regularity for fractional $p$-harmonic
functions when $p\ge2$ and $sp>p-2$.
For related results, including the singular case $1<p<2$, see
\cite{BiswasSen2026,LeeOkSong2026,Zhang2026}.

We next turn to the integrability of the gradient.
For nonlocal equations with VMO coefficients,
Calder\'on--Zygmund estimates below the gradient level
were obtained by Nowak~\cite{Nowak2023} in the linear case
and by Diening and Nowak~\cite{DieningNowak2025} for $p\ge2$.
At the gradient level, B\"ogelein, Duzaar, Liao and Moring
\cite{BogeleinDuzaarLiaoMoring2025} proved that local weak
solutions of the fractional $p$-Poisson equation with $sp>p-1$
satisfy $\nabla u\in L^{r(p-1)}_{\rm loc}$ for
$f\in L^r_{\rm loc}$ and $p/(p-1)<r<\infty$.
They subsequently obtained the sharp subcritical estimate
\cite[Theorem~1.1]{BogeleinDuzaarLiaoMoring2026}
\[
f\in L^r_{\rm loc}
\quad\Longrightarrow\quad
\nabla u\in L^{\frac{nr(p-1)}{n-\beta r}}_{\rm loc},
\qquad
\max\left\{1,\frac{np}{n(p-1)+p\beta}\right\}
<r<Q,\quad Q=\frac n\beta.
\]
For $p\ge2$ and $r>Q$, Giovagnoli and Jesus
\cite[Theorem~1.1]{GiovagnoliJesus2026}
proved interior $C^{1,\alpha}$ regularity for local weak
solutions with $f\in L^r_{\rm loc}$.

For critical data $f\in L^{Q,q}_{\rm loc}$, $1\le q\le\infty$,
the subcritical estimate
\cite[Theorem~1.1]{BogeleinDuzaarLiaoMoring2026} implies that
every local weak solution satisfies $\nabla u\in L^k_{\rm loc}$
for all $1\le k<\infty$. Indeed, $f\in L^r_{\rm loc}$ for
every $1\le r<Q$ and $nr(p-1)/(n-\beta r)\to\infty$ as
$r\uparrow Q$.

For SOLA of \eqref{eq:main}, Theorem~\ref{thm:lorentz-exponential}
gives continuity of $\nabla u$ for $q=1$ and local exponential
integrability with the optimal power for $1<q\le\infty$.

\subsection{Main difficulties and new ideas}

Fix a point $x_0$ where the Riesz potential is finite.
The main difficulty in proving Theorem~\ref{thm:riesz-gradient}
is to show that the slopes of the affine approximations converge.
Summing the error bounds from the $L^m$ comparison estimate
leads to the Wolff potential, which may be infinite at $x_0$. For solutions close to an affine function with nonzero
slope, we establish a new $L^1$ comparison estimate
with linear dependence on the measure. We introduce
a mixed excess to preserve this linear dependence
throughout the iteration.

Inspired by the approach of Kuusi, Nowak and Sire
\cite{KuusiNowakSire2024} in the linear case, we approximate
$u$ by affine functions on the balls $B_{r_i}(x_0)$, where
$r_i=\theta^i r_0$. At each scale $r_i$, consider the affine excess
\[
    E_i:=\Psi_m(u;x_0,r_i)
    =\inf_{\ell\ \mathrm{affine}}
    \mathcal D_m(u-\ell;x_0,r_i),
\]
where $\mathcal D_m$ is defined in \eqref{eq:data-affine}.
By Lemma~\ref{lem:affine-minimizer}, the infimum is attained
by an affine function $\ell_i$. Write $a_i:=\nabla\ell_i$.

To estimate $E_{i+1}$, let $U$ be an energy approximation of $u$
rescaled from $B_{r_i}(x_0)$ to $B_1$, with rescaled datum $\nu$.
Let $v$ solve $(-\Delta_p)^s v=0$ in $B_1$ with $v=U$ outside
$B_1$. The $L^m$ comparison estimate
of Lemma~\ref{lem:mean-measure-comparison} gives
$\int_{B_1}|U-v|^m\,\diff x\le C|\nu|(B_1)$.
By Lemma~\ref{lem:mean-homogeneous-decay}, the affine excess
of $v$ on $B_\theta$ is at most $C\theta^\eta$ times that on
$B_1$, with $C,\eta>0$ independent of the slope.
In Lemma~\ref{lem:mean-one-step} we choose $\theta$ so that
$C\theta^\eta\le 1/2$, combine the two estimates and pass to
the limit to obtain
\[
    E_{i+1}\le \frac12 E_i+C_\theta D_i,
    \qquad
    D_i:=\left(\frac{|\mu|(B_{2r_i}(x_0))}
    {(2r_i)^{n-\beta}}\right)^{1/m}.
\]
The power $1/m$ in $D_i$ arises from taking the $m$th root
in the comparison estimate. In \cite[Lemma~5.3]{LiZhang2026}
we used the finiteness of the Wolff potential to obtain
$\sum_i D_i<\infty$. Summing the above inequality then gives
$\sum_i E_i<\infty$. Since
\[
    |a_{i+1}-a_i|\le C(E_i+E_{i+1}),
\]
the slopes form a Cauchy sequence.

Finiteness of the Riesz potential gives $\sum_i D_i^m<\infty$.
Since $m>1$, the series $\sum_i D_i$ may diverge. The recurrence
still gives $E_i\to0$, but this does not suffice to prove
convergence of the slopes.

Set $q_i:=2^{n-\beta}D_i^m$ and fix $K$ sufficiently large.
We look for the first index $j$ such that
\[
    |a_j|>K\Bigl[E_j+\Bigl(\sum\nolimits_{i\ge j}q_i\Bigr)^{1/m}\Bigr].
\]
If no such index exists, then $a_i\to0$ and the minimizers
yield an affine expansion of $u$ at $x_0$ in the $L^m$ sense
with zero slope.

Otherwise, taking the first such $j$ allows us to control
$|a_j-a_0|$ (see Step~2 of the proof of
Proposition~\ref{prop:affine-limit}). We fix $A:=|a_j|$ and
rescale $u$ as $u(x_0+r_i\,\cdot)/(r_iA)$ for $i\ge j$.
At $r_j$ the normalized slope has length one and the mixed
excess $\mathcal H$ in \eqref{eq:mixed-excess} is small
by \eqref{eq:riesz-excess-conversion}.

Let $U$ be an energy approximation rescaled as above, with
datum $\nu$, and let $v$ be its fractional $p$-harmonic
replacement in $B_1$. The first term in $\mathcal H(U-v)$
requires an $L^1$ estimate. By H\"older's inequality, the $L^m$
bound in Lemma~\ref{lem:mean-measure-comparison} gives only
\[
    \int_{B_1}|U-v|\,\diff x\le C|\nu|(B_1)^{1/m}.
\]
Passing to the limit at each fixed scale $r_i$ would give
the bound $CD_i/A$, which need not be summable over $i$.

In Lemma~\ref{lem:riesz-comparison} we obtain the linear bound
\[
    \int_{B_1}|U-v|\,\diff x\le C|\nu|(B_1)
\]
whenever $\mathcal H(U-\ell)$ is sufficiently small for some
affine function $\ell$ with $1/2\le|\nabla\ell|\le2$.
To prove this $L^1$ estimate, we use the closeness of $U$
to $\ell$ and the lower bound on $|\nabla\ell|$ to find
two sets of uniformly positive measure in $B_3\setminus B_1$
on which the values of $U$ are separated by at least one.
For almost every $x\in B_1$, we then have $|U(x)-U(y)|\ge1/2$
for all $y$ in one of these sets. Since $U=v$ outside $B_1$,
the monotonicity of $J_p$ on these pairs yields the estimate.

Applying the $L^1$ and $L^m$ estimates to the respective terms
in the mixed excess, we obtain
\[
    \mathcal H(U-v)\le C|\nu|(B_1).
\]
In Lemma~\ref{lem:riesz-homogeneous} we use the Schauder estimate
of Fern\'andez-Real and Ros-Oton~\cite[Theorem~1.4]{FernandezRealRosOton2024}
and interpolation to prove decay of the mixed excess for $v$
and to bound $|\nabla v(0)-\nabla\ell|$ by $C\mathcal H(v-\ell)$.

Passing to SOLA in Lemma~\ref{lem:riesz-one-step}, we retain
the linear dependence on $|\nu|(B_1)$ and obtain a summable
error $C_\theta(D_i/A)^m$ at scale $r_i$.
Starting with $L_j=\ell_j$, we construct affine functions
$L_i$ by iteration.
For $H_i:=\mathcal H((u-L_i)(x_0+r_i\,\cdot)/(r_iA))$, we have
\[
H_{i+1}\le\frac12 H_i+C_\theta(D_i/A)^m,
\qquad
|\nabla L_{i+1}-\nabla L_i|
\le CA\big(H_i+(D_i/A)^m\big).
\]
The smallness of $H_j$ and $\sum_{i\ge j}(D_i/A)^m$ ensures
that $H_i$ remains small and $A/2\le|\nabla L_i|\le2A$ at
each step. Summing the first inequality gives
$\sum_{i\ge j}H_i<\infty$. The second then gives summable
slope increments (see Step~3 of the proof of
Proposition~\ref{prop:affine-limit}).

In both cases we obtain an affine expansion of $u$ at $x_0$
in the $L^m$ sense and a Riesz potential bound for its slope $a_*$.
In Section~\ref{sec:mean-gradient} we show that $x_0$ is a
Lebesgue point of $\nabla u$ with value $a_*$. The bound for
$a_*$ then gives the pointwise gradient estimate in
Theorem~\ref{thm:riesz-gradient}.

\subsection*{Organization of the paper}

Section~\ref{sec:preliminaries} recalls the definition of SOLA and
collects the preliminary estimates.  For completeness, we include
simplified proofs of two estimates from our earlier work.
Section~\ref{sec:harmonic-replacement} gives the $L^m$ comparison
estimate for energy solutions and their fractional $p$-harmonic
replacements. Section~\ref{sec:affine-excess} establishes decay
of the affine excess for homogeneous solutions, with constants
independent of the slope. In Section~\ref{sec:riesz} we prove
the $L^1$ comparison estimate and use it to obtain an affine
expansion in the $L^m$ sense for SOLA at points where the Riesz
potential is finite. Finally, in
Section~\ref{sec:mean-gradient} we identify the limiting slope
with the weak gradient almost everywhere and use
Proposition~\ref{prop:weak-affine} to prove \eqref{eq:riesz-lebesgue}.
We then establish the critical Lorentz estimates and give examples
showing sharpness.

    \section{Preliminaries}
    \label{sec:preliminaries}

    Unless otherwise stated, $C$ and $c$ denote positive constants that depend
    only on $n,p,s$ and may change from line to line.
    For balls centered at the origin, we write $B_r=B_r(0)$.

    \subsection{Function spaces and notation}\label{subsec:spaces}
    For fractional Sobolev spaces and their embeddings, see \cite{DiNezzaPalatucciValdinoci2012}.

    For an open set $U\subset\R^n$, $s\in(0,1)$ and $p\in(1,\infty)$, write
    \[
        [w]_{W^{s,p}(U)}^p:=\iint_{U\times U}\frac{|w(x)-w(y)|^p}{|x-y|^{n+sp}}\,\diff x\diff y.
    \]
    We define the tail space by
    \[
        L_{sp}^{p-1}(\R^n):=\left\{w\in L^{p-1}_{\mathrm{loc}}(\R^n):
        \int_{\R^n}\frac{|w(y)|^{p-1}}{(1+|y|)^{n+sp}}\,\diff y<\infty\right\}.
    \]
    For an open set $U\subset\R^n$, we also write
    \[
        C_c^\infty(U)
        :=\{\varphi\in C_c^\infty(\R^n):
        \supp\varphi\Subset U\},
        \qquad
        W^{s,p}_0(U)
        :=\overline{C_c^\infty(U)}^{\,W^{s,p}(\R^n)}.
    \]
    We distinguish the closure above from the space
    \[
        X_0^{s,p}(U)
        :=
        \{w\in W^{s,p}(\R^n):
        w=0\ \text{a.e. in }\R^n\setminus U\}.
    \]
    In general, $W_0^{s,p}(U)\subset X_0^{s,p}(U)$. For a ball $B$,
    \[
        W_0^{s,p}(B)=X_0^{s,p}(B).
    \]
    To prove the reverse inclusion, let $B=B_r(x_0)$ and $w\in X_0^{s,p}(B)$.
    For $0<\lambda<1$, define
    \[
        w_\lambda(x)=w\big(x_0+(x-x_0)/\lambda\big).
    \]
    Then $\supp w_\lambda\subset\overline B_{\lambda r}(x_0)$ and
    $w_\lambda\to w$ in $W^{s,p}(\R^n)$ as $\lambda\uparrow1$.
    For smooth functions with compact support, this convergence follows
    by dominated convergence. The general case follows by density and the
    scaling identities
    \[
        \|w_\lambda\|_{L^p(\R^n)}=\lambda^{n/p}\|w\|_{L^p(\R^n)},\qquad
        [w_\lambda]_{W^{s,p}(\R^n)}
        =\lambda^{n/p-s}[w]_{W^{s,p}(\R^n)}.
    \]
    We now convolve $w_\lambda$ with a standard nonnegative mollifier of radius
    $\varepsilon<(1-\lambda)r$. The resulting smooth function has compact support in the ball.
    Letting first $\varepsilon\downarrow0$ and then $\lambda\uparrow1$ gives the desired approximation.
    If $|w|\le1$, the approximating functions satisfy the same bound.
    We use this fact in Section~\ref{sec:harmonic-replacement} to estimate integrals against the measure.

    We also write
    \[
        p':=\frac p{p-1},\qquad J_p(t):=|t|^{p-2}t,\qquad \delta u(x,y):=u(x)-u(y).
    \]

    Let $U\subset\R^n$ be measurable. For a measurable function
    $f$ on $U$, we define the decreasing rearrangement of $|f|$ by
    \[
        f^*(t):=\inf\big\{\lambda\ge0:
        |\{x\in U:|f(x)|>\lambda\}|\le t\big\},
        \qquad 0<t<|U|.
    \]
    For $1<Q<\infty$ and $1\le q<\infty$, we use the Lorentz quasi-norm
    \[
        \|f\|_{L^{Q,q}(U)}
        =\left(\int_0^{|U|}\big(t^{1/Q}f^*(t)\big)^q\,\frac{\diff t}{t}\right)^{1/q}.
    \]
    For $q=\infty$, we take the supremum of $t^{1/Q}f^*(t)$ over $0<t<|U|$.
    Since $|f|$ and $f^*$ have the same distribution function,
    we have $L^{Q,Q}(U)=L^Q(U)$ with equality of norms.

    \subsection{Energy approximations and SOLA}
    We use energy solutions for the approximating problems.
    \begin{definition}[Energy solution]\label{def:weak}
        Let $f\in(W^{s,p}_0(\Omega))'$. We call $u\in X_0^{s,p}(\Omega)$ an energy
        solution of the Dirichlet problem with zero exterior data if
        \begin{equation*}
            \iint_{\R^n\times\R^n}
            \frac{J_p(\delta u(x,y))\delta\varphi(x,y)}{|x-y|^{n+sp}}
            \,\diff x\diff y
            =\langle f,\varphi\rangle
            \qquad\text{for every }\varphi\in C_c^\infty(\Omega).
        \end{equation*}
    \end{definition}
    For $u\in W^{s,p}(\R^n)$, H\"older's inequality gives
    \[
        \left|\iint_{\R^n\times\R^n}
        \frac{J_p(\delta u)\delta\varphi}{|x-y|^{n+sp}}\,\diff x\diff y\right|
        \le [u]_{W^{s,p}(\R^n)}^{p-1}[\varphi]_{W^{s,p}(\R^n)} .
    \]
    By density, the identity extends to all test functions in $W^{s,p}_0(\Omega)$.

    We use \cite[Definitions~1 and~2]{KuusiMingioneSire2015} with zero exterior
    data. Let
    \[
        \overline q:=\min\left\{\frac{n(p-1)}{n-s},p\right\}.
    \]
    \begin{definition}[SOLA]\label{def:sola}
        Let $\mu\in\mathcal M(\Omega)$ and extend it by zero to $\R^n$.
        A function $u$ that vanishes almost everywhere outside $\Omega$
        is a SOLA of \eqref{eq:main} if the following conditions hold.
        For some $h\in(0,s)$ and $q\in[m,\overline q)$, we have $u\in W^{h,q}(\Omega)$.
        Moreover, $u$ satisfies the distributional identity
        \begin{equation*}
            \iint_{\R^n\times\R^n}
            \frac{J_p(\delta u(x,y))\delta\varphi(x,y)}{|x-y|^{n+sp}}
            \,\diff x\diff y
            =\int_\Omega\varphi\,\diff\mu
            \qquad\text{for every }\varphi\in C_c^\infty(\Omega).
        \end{equation*}
        There also exists a sequence $\{u_j\}\subset W^{s,p}(\R^n)$ of solutions to the
        approximating Dirichlet problems
        \begin{equation*}
            \begin{cases}
                (-\Delta_p)^s u_j=\mu_j & \text{in }\Omega,\\
                u_j=0 & \text{in }\R^n\setminus\Omega,
            \end{cases}
        \end{equation*}
        in the sense of Definition~\ref{def:weak} such that
        \begin{equation}\label{eq:sola-convergence}
            u_j\to u\quad\text{a.e. in }\R^n
            \quad\text{and locally in }L^q(\R^n).
        \end{equation}
        Here the functions $\mu_j\in C_c^\infty(\R^n)$ converge weakly to $\mu$ as measures
        in $\Omega$ and satisfy
        \begin{equation}\label{eq:sola-measure-control}
            \limsup_{j\to\infty}|\mu_j|(B)\le|\mu|(\overline B)
            \qquad\text{for every ball }B\subset\R^n.
        \end{equation}
    \end{definition}
    The exponent $m$ is admissible because $p>2$ and $m<\overline q$.
    Since $p>2-s/n$, \cite[Theorem~1.1]{KuusiMingioneSire2015} yields a SOLA for every finite signed
    measure. The solution constructed there belongs to $W^{h,q}(\Omega)$ for all
    $0<h<s$ and $m\le q<\overline q$.
    We may impose zero exterior data at every step of the approximation. Let $\varrho_{\varepsilon_j}$ be standard nonnegative mollifiers
    supported in $B_{\varepsilon_j}$, with $\varepsilon_j\downarrow0$. Choosing $\mu_j=\varrho_{\varepsilon_j}*\mu$ gives
    \[
        |\mu_j|(B_r(x))
        \le |\mu|(B_{r+\varepsilon_j}(x))
        \longrightarrow |\mu|(\overline B_r(x)).
    \]
    This explains the use of the closed ball in \eqref{eq:sola-measure-control}.

Let $u_j$ be the approximating sequence for a SOLA $u$
    and choose a ball $B$ containing $\overline\Omega$.
        Since the functions vanish outside the domain and $q\ge m$,
    H\"older's inequality gives
    \[
        \|u_j-u\|_{L^m(\R^n)}
        \le |B|^{1/m-1/q}\|u_j-u\|_{L^q(B)}\longrightarrow0.
    \]
    In particular,
    \begin{equation}\label{eq:sola-tail-class}
        u_j\to u\text{ in }L^m(\R^n),\qquad u\in L_{sp}^m(\R^n).
    \end{equation}
    For each fixed $r>0$, we have
    \[
        \Tail_{m,sp}(u_j-u;x_0,r)^m
        \le r^{-n}\|u_j-u\|_{L^m(\R^n)}^m
    \]
    and hence the tails converge. We do not need this convergence to be
    uniform as $r\downarrow0$.

    For the homogeneous equation, we use the following definition.
    \begin{definition}[Local weak solution]\label{def:local-weak}
        Let $B\subset\R^n$ be a ball. A function
        \[
            v\in W^{s,p}_{\mathrm{loc}}(B)\cap L_{sp}^{p-1}(\R^n)
        \]
        is a local weak solution of $(-\Delta_p)^sv=0$ in $B$ if
        \[
            \iint_{\R^n\times\R^n}
            \frac{J_p(\delta v(x,y))\delta\varphi(x,y)}{|x-y|^{n+sp}}
            \,\diff x\diff y=0
            \qquad\text{for every }\varphi\in C_c^\infty(B).
        \]
    \end{definition}

    In Definition~\ref{def:local-weak} we may also test with any
    $\varphi\in W^{s,p}(B)$ compactly supported in $B$, after extending it by zero.
    To see this, choose balls $B',U$ such that $\supp\varphi\Subset B'\Subset U\Subset B$.
    For every $\psi\in W^{s,p}(\R^n)$ supported in $B'$, we have
    \[
        \iint_{\R^n\times\R^n}
        \frac{|J_p(\delta v)\delta\psi|}{|x-y|^{n+sp}}\,\diff x\diff y
        \le [v]_{W^{s,p}(U)}^m[\psi]_{W^{s,p}(U)}
        +C(v,B',U)\|\psi\|_{L^p(B')}.
    \]
    H\"older's inequality on $U\times U$ gives the first term.
    By symmetry, it remains to consider $x\in B'$ and $y\notin U$.
    The bound $|x-y|^{-n-sp}\le C(B',U)(1+|y|)^{-n-sp}$ and the assumption $v\in L^m_{sp}(\R^n)$ give the second term.
    Since $\supp\varphi$ lies at a positive distance from $\partial B$, the zero extension
    of the test function belongs to $W^{s,p}(\R^n)$. By mollification, we obtain
    $\varphi_i\in C_c^\infty(B')$ converging to $\varphi$ in $W^{s,p}(\R^n)$.
    Applying the preceding estimate with $\psi=\varphi_i-\varphi$ proves the claim.

    \subsection{Algebraic inequalities}

    We recall two inequalities from \cite[Lemma~2.2]{BogeleinDuzaarLiaoMoring2025}.
    \begin{lemma}\label{lem:algebra}
        Let \(p\ge2\). There exists \(C=C(p)\ge1\) such that for all \(a,b\in\R\),
        \begin{equation*}
            C^{-1}(|a|+|b|)^{p-2}|a-b|^2
            \le
            \bigl(J_p(a)-J_p(b)\bigr)(a-b)
            \le
            C(|a|+|b|)^{p-2}|a-b|^2.
        \end{equation*}
        In particular,
        \begin{equation}\label{eq:pcoercive}
            |a-b|^p
            \le
            C\bigl(J_p(a)-J_p(b)\bigr)(a-b).
        \end{equation}
    \end{lemma}

    \subsection{Poincar\'e and tail estimates}

  We recall two forms of the fractional Poincar\'e inequality.
    \begin{lemma}\label{lem:fractional-poincare}
        Let $0<s<1$ and $1\le p<\infty$, and let $B_r=B_r(x_0)\subset\R^n$ be a ball.
        Then for every $w\in W^{s,p}(B_r)$,
        \begin{equation*}
            \|w-(w)_{B_r}\|_{L^p(B_r)}
            \le Cr^s[w]_{W^{s,p}(B_r)}.
        \end{equation*}
        If $w\in W^{s,p}_0(B_r)$, then for some $C=C(n,p,s)$ we also have
        \begin{equation*}
            \|w\|_{L^p(B_r)}
            \le Cr^s[w]_{W^{s,p}(\R^n)}.
        \end{equation*}
    \end{lemma}
    \begin{proof}
        By Jensen's inequality and the bound $|x-y|\le2r$ on $B_r\times B_r$,
        \[
            \int_{B_r}|w-(w)_{B_r}|^p\,\diff x
            \le\frac1{|B_r|}\iint_{B_r\times B_r}|w(x)-w(y)|^p\,\diff x\diff y
            \le Cr^{sp}[w]_{W^{s,p}(B_r)}^p.
        \]
        For $w\in W^{s,p}_0(B_r(x_0))$, extend the function by zero.
        Restricting the outer integral to the ball and the inner integral
        to $y\in B_{3r}(x_0)\setminus B_{2r}(x_0)$ gives
        \[
            [w]_{W^{s,p}(\R^n)}^p
            \ge\int_{B_r(x_0)}|w(x)|^p
            \int_{B_{3r}(x_0)\setminus B_{2r}(x_0)}
            |x-y|^{-n-sp}\,\diff y\diff x
            \ge cr^{-sp}\|w\|_{L^p(B_r(x_0))}^p.
        \]
        Taking the $p$th root in each inequality proves the lemma.
    \end{proof}

In the following variant of \cite[Lemma~2.6]{LiZhang2026},
    the normalized tail decays with any exponent $0<\eta\le\alpha$
    such that $m\eta<\beta$.

    \begin{lemma}\label{lem:taylor-affine-tail}
        Let $0<c\le1$ and let $L$ be an affine function. Suppose that for some
        $H\ge0$ and $\alpha>0$,
        \[
            |g(x)-L(x)|\le H|x|^{1+\alpha}\quad(x\in B_c),
            \qquad
            \int_{\R^n\setminus B_c}\frac{|g(y)-L(y)|^m}{|y|^{n+sp}}\,\diff y\le H^m .
        \]
        If $0<\eta\le\alpha$ and $m\eta<\beta$, then for every $0<\rho\le c$,
        \[
            \frac{\|g-L\|_{L^\infty(B_\rho)}+\Tail_{m,sp}(g-L;0,\rho)}{\rho}
            \le C H\rho^\eta ,
        \]
        where $C=C(n,p,s,\eta)$.
    \end{lemma}
    \begin{proof}
        Let $w=g-L$. Since $\rho\le c\le1$ and $\alpha\ge\eta$, the pointwise bound gives
        $\rho^{-1}\|w\|_{L^\infty(B_\rho)}\le H\rho^\eta$.
        To estimate the tail, we split the integral at radius $c$.
        Using $sp-m=\beta$ and integrating in polar coordinates over the annulus, we find
        \begin{align*}
            \rho^{-m}\Tail_{m,sp}(w;0,\rho)^m
            &=\rho^\beta\left(\int_{B_c\setminus B_\rho}
                 +\int_{\R^n\setminus B_c}\right)
                 \frac{|w(y)|^m}{|y|^{n+sp}}\,\diff y\\
            &\le C H^m\rho^\beta
                 \left(\int_\rho^c t^{m(1+\eta)-sp}\,\frac{\diff t}{t}+1\right)\\
            &\le C H^m\left(\frac{\rho^{m\eta}}{\beta-m\eta}
                    +\rho^\beta\right).
        \end{align*}
        Since $m\eta<\beta$, the desired estimate follows by taking the $m$th root.
    \end{proof}

    \subsection{A Schauder estimate for equations in divergence form}
    \label{subsec:preliminary-schauder}

    When the slope is large, we use a Schauder estimate for nonlocal
    equations in divergence form. We first give the assumptions on the kernel
    and state the weak formulation.

    Let $2\mathfrak s\in(0,2)$ and let $K:(\R^n\times\R^n)\setminus\{x=y\}\to[0,\infty)$
    be a measurable kernel such that
    \begin{equation*}
        K(x,y)=K(y,x)\qquad\text{for a.e. }(x,y)\in\R^n\times\R^n.
    \end{equation*}
    Given $\alpha\in(0,1]$ and $\lambda,\Lambda,M>0$, we write
    \[
        K\in\mathscr K(2\mathfrak s,\alpha;\lambda,\Lambda,M)
    \]
    if, for all $x,h\in\R^n$, $\rho>0$, and $\xi\in\R^n$,
    \begin{align}
        \rho^{2\mathfrak s}
        \int_{B_{2\rho}(x)\setminus B_\rho(x)}K(x,y)\,\diff y
        &\le \Lambda,
        \label{eq:linear-kernel-upper}\\
        \rho^{2\mathfrak s-2}
        \int_{B_\rho(x)}|\xi\cdot(x-y)|^2K(x,y)\,\diff y
        &\ge \lambda|\xi|^2,
        \label{eq:linear-kernel-lower}\\
        \int_{B_{2\rho}(x)\setminus B_\rho(x)}
        |K(x+h,y+h)-K(x,y)|\,\diff y
        &\le M|h|^\alpha\rho^{-2\mathfrak s},
        \label{eq:linear-kernel-translation}\\
        \int_{B_{2\rho}\setminus B_\rho}
        |K(x,x+z)-K(x,x-z)|\,\diff z
        &\le M\rho^{\alpha-2\mathfrak s}.
        \label{eq:linear-kernel-almost-even}
    \end{align}
    For a bounded open set $D\subset\R^n$, let
    \[
        \mathcal Q(D):=(\R^n\times\R^n)
        \setminus\bigl((\R^n\setminus D)\times(\R^n\setminus D)\bigr)
    \]
    and let
    \[
        \mathcal H_K(D):=
        \left\{W:\
        \iint_{\mathcal Q(D)}|W(x)-W(y)|^2K(x,y)\,\diff x\diff y<\infty
        \right\}.
    \]
    Whenever the integral is absolutely convergent, we write
    \[
        \mathcal E_K(V,\varphi)
        :=\iint_{\R^n\times\R^n}
        \delta V(x,y)\delta\varphi(x,y)K(x,y)\,\diff x\diff y.
    \]
    For $W\in\mathcal H_K(D)$ and $F\in L^1_{\mathrm{loc}}(D)$,
    we say that $\mathcal L_KW=F$ holds weakly in $D$ if
    \[
        \mathcal E_K(W,\varphi)=\int_D F\varphi\,\diff x
        \qquad\text{for every }\varphi\in C_c^\infty(D).
    \]

    In Section~\ref{sec:affine-excess}, the local $C^{1,\alpha}$ regularity of
    the remainder follows from Section~\ref{subsec:preliminary-homogeneous-C1a}.
 To bound its $C^{1,\alpha}$ norm, we use the following scaled
    Schauder estimate.

    \begin{lemma}[Theorem~1.4,~\cite{FernandezRealRosOton2024}]
        \label{lem:fixed-radius-schauder}
        Let $n>2\mathfrak s$, $2\mathfrak s\in(1,2)$, and
        \[
            0<\alpha<2\mathfrak s-1,
            \qquad
            q_\alpha
            :=
            \frac{n}{2\mathfrak s-(1+\alpha)}.
        \]
        Assume that $K\in\mathscr K (2\mathfrak s,\alpha;\lambda,\Lambda,M)$. Let $W\in
        \mathcal H_K(B_{1/2})
        \cap C_{\mathrm{loc}}^{1,\alpha}(B_{1/2})
        \cap L^\infty(\R^n)$
        be a weak solution of
        \[
            \mathcal L_KW=F
            \qquad\text{in }B_{1/2},
            \qquad
            F\in L^{q_\alpha}(B_{1/2}).
        \]
        Then, with $C=C(n,\mathfrak s,\alpha,\lambda,\Lambda,M)$,
        \begin{equation*}
            \|W\|_{C^{1,\alpha}(B_{1/4})}
            \le
            C\left(
            \|W\|_{L^\infty(\R^n)}
            +
            \|F\|_{L^{q_\alpha}(B_{1/2})}
            \right).
        \end{equation*}
    \end{lemma}

    \begin{proof}
        We deduce the estimate from \cite[Theorem~1.4]{FernandezRealRosOton2024}, keeping track of the scaling
        and the normalization in the weak formulation.
        Let $\sigma=2\mathfrak s$ and $d=1/2$, and define
        \[
            V(X)=W(dX),\qquad K_d(X,Y)=d^{n+\sigma}K(dX,dY).
        \]
        A change of variables in \eqref{eq:linear-kernel-upper} and
        \eqref{eq:linear-kernel-lower} leaves $\Lambda$ and $\lambda$ unchanged.
        In \eqref{eq:linear-kernel-translation} and \eqref{eq:linear-kernel-almost-even}, the constant becomes
        $d^\alpha M\le M$. For $\psi\in C_c^\infty(B_1)$, we test the equation with
        $\varphi(x)=\psi(x/d)$ to obtain
        \[
            \frac12\mathcal E_{K_d}(V,\psi)
            =\frac{d^{\sigma-n}}2\mathcal E_K(W,\varphi)
            =\int_{B_1}\frac{d^\sigma}2 F(d X)\psi(X)\,\diff X.
        \]
        The factor $1/2$ agrees with the normalization in \cite[Definition~4.1]{FernandezRealRosOton2024}.
        The same change of variables gives $V\in\mathcal H_{K_d}(B_1)$.
        Since $n>\sigma$, we have $q_\alpha>n/\sigma>2n/(n+\sigma)$, as required in that definition.

        We choose $\varepsilon=\alpha/2$ in the cited theorem. Since the exponent
        $1+\alpha$ lies strictly between $1$ and $\sigma$, the theorem requires
        no further assumption on the kernel. For the rescaled datum we have
        \[
            \|d^\sigma F(d\,\cdot)\|_{L^{q_\alpha}(B_1)}
            =d^{\sigma-n/q_\alpha}\|F\|_{L^{q_\alpha}(B_d)}
            =d^{1+\alpha}\|F\|_{L^{q_\alpha}(B_d)}.
        \]
        We apply the theorem on $B_1$ and scale back to $B_{d/2}$ to obtain
        the desired estimate.
    \end{proof}

    \subsection{Interior regularity for fractional \texorpdfstring{$p$}{p}-harmonic functions}
    \label{subsec:preliminary-homogeneous-C1a}

    The next result provides the regularity needed to apply
    Lemma~\ref{lem:fixed-radius-schauder} in Section~\ref{sec:affine-excess}.

    \begin{lemma}[Theorem~1.1,~\cite{GiovagnoliJesusSilvestre2025}]
        \label{lem:fixed-radius-homogeneous-C1a}
        Let $s\in(0,1)$ and $2\le p<\frac{2}{1-s}$. Suppose that $U$ is a local weak solution of
        \[
            (-\Delta_p)^sU=0
            \qquad\text{in }B_2.
        \]
        Then there exist $\alpha\in(0,1)$ and $C\ge1$, depending only on
        $n,p,s$, such that $U\in C^{1,\alpha}(B_1)$ and
        \begin{equation*}
            \|U\|_{C^{1,\alpha}(B_1)}
            \le
            C\left[
            \|U\|_{L^\infty(B_2)}
            +
            \left(
            \int_{\R^n\setminus B_2}
            \frac{|U(z)|^{p-1}}{|z|^{n+sp}}\,\diff z
            \right)^{1/(p-1)}
            \right].
        \end{equation*}
    \end{lemma}

    \section{Harmonic replacement and comparison estimates}
    \label{sec:harmonic-replacement}

We first construct the fractional $p$-harmonic replacement.
    Following \cite[Lemmas~3.1--3.4]{LiZhang2026}, we then derive
    the interior estimates, the equation for the affine remainder
    and the $L^{p-1}$ comparison estimate.

    Let $1<p<\infty$, $s\in(0,1)$, and $u\in W^{s,p}(\R^n)$. For a ball
    $B_r(x_0)\Subset\Omega$, define
    \[
        \mathcal X_u(B_r(x_0))
        :=
        u+W^{s,p}_0(B_r(x_0))
    \]
    and
    \[
        \mathscr E(w)
        :=
        \frac1p
        \iint_{\R^n\times\R^n}
        \frac{|\delta w(x,y)|^p}{|x-y|^{n+sp}}
        \,\diff x\,\diff y.
    \]
    We minimize $\mathscr E$ over $\mathcal X_u(B_r(x_0))$.
    Let $v_j=u+w_j$ be a minimizing sequence. By the triangle inequality,
    \[
        [w_j]_{W^{s,p}(\R^n)}
        \le \big(p\mathscr E(v_j)\big)^{1/p}+[u]_{W^{s,p}(\R^n)}.
    \]
    By Lemma~\ref{lem:fractional-poincare}, the sequence $w_j$ is bounded in
    $W^{s,p}_0(B_r(x_0))$. Passing to a weakly convergent subsequence and using
    weak lower semicontinuity, we obtain a minimizer $v$.
    If $v_1,v_2$ are minimizers, then $\mathscr E((v_1+v_2)/2)$ also equals the minimum.
    Strict convexity of the integrand therefore gives
    $\delta v_1=\delta v_2$ almost everywhere. Thus $v_1-v_2$ is constant.
    Since the two functions agree outside the ball, $v_1=v_2$.

    We call $v$ the fractional $p$-harmonic replacement of $u$ in $B_r(x_0)$.
    For every $\varphi\in W^{s,p}_0(B_r(x_0))$, the first variation gives
    \[
        0=\left.\frac{\diff}{\diff t}\mathscr E(v+t\varphi)\right|_{t=0}
        =\iint_{\R^n\times\R^n}
        \frac{J_p(\delta v)\delta\varphi}{|x-y|^{n+sp}}\,\diff x\diff y.
    \]
    In particular,
    \begin{equation}\label{eq:harmonic-replacement}
        \begin{cases}
            (-\Delta_p)^s v=0
            &\text{weakly in }B_r(x_0),\\
            v=u
            &\text{a.e. in }\R^n\setminus B_r(x_0).
        \end{cases}
    \end{equation}

    \subsection{Homogeneous estimates}
We now return to the assumptions in \eqref{eq:gradient-parameter-range}
    and state both interior estimates for $v-c$, where $c\in\R$ is arbitrary.
    \begin{lemma}
        \label{lem:local-boundedness}
        Let $v\in W^{s,p}(\R^n)$ be a weak solution of \eqref{eq:harmonic-replacement}.
        There exists $C=C(n,p,s)$ such that for every $c\in\R$,
        \begin{equation}\label{eq:local-boundedness}
            \|v-c\|_{L^\infty(B_{r/2}(x_0))}
            \le C\left[
            \left(\fint_{B_r(x_0)}|v-c|^p\,\diff x\right)^{1/p}
            +\Tail_{p-1,sp}(v-c;x_0,r)
            \right].
        \end{equation}
    \end{lemma}

    \begin{proof}
        Write $B_t=B_t(x_0)$ and $w=v-c$. Since $w$ is a local weak
        solution of the homogeneous equation in $B_r$, we apply
        \cite[Theorem~3.2 and Remark~3.3]{BrascoLindgrenSchikorra2018}
        with zero datum, $R=3r/4$ and $\sigma=2/3$. Using $\sigma R=r/2$
        and $|B_r|/|B_R|=(4/3)^n$, we obtain
        \[
            \|w\|_{L^\infty(B_{r/2})}
            \le C\left[
            \left(\fint_{B_r}|w|^p\,\diff x\right)^{1/p}
            +\Tail_{m,sp}(w;x_0,r/2)\right].
        \]
        Splitting the tail integral at radius $r$ and applying
        H\"older's inequality on the annulus gives
        \begin{align*}
            \Tail_{m,sp}(w;x_0,r/2)^m
            &\le (r/2)^{-n}\int_{B_r\setminus B_{r/2}} |w|^m\,\diff y
               +2^{-sp}\Tail_{m,sp}(w;x_0,r)^m\\
            &\le C\left(\fint_{B_r}|w|^p\,\diff y\right)^{m/p}
               +2^{-sp}\Tail_{m,sp}(w;x_0,r)^m .
        \end{align*}
        Taking the $m$th root and combining the two estimates gives
        \eqref{eq:local-boundedness}.
    \end{proof}

    \begin{lemma}\label{lem:homogeneous-C1a}
        Let $v\in L^\infty(B_r(x_0))$ be a local weak solution of $(-\Delta_p)^sv=0$ in $B_r(x_0)$.
        There exist $\alpha_0\in(0,1)$ and $C\ge1$, depending only on
        $n,p,s$, such that for every $c\in\R$,
        \begin{align*}
            r\|\nabla v\|_{L^\infty(B_{r/2}(x_0))}
            +r^{1+\alpha_0}[\nabla v]_{C^{0,\alpha_0}(B_{r/2}(x_0))}
            \le C\big[\|v-c\|_{L^\infty(B_r(x_0))}
            +\Tail_{m,sp}(v-c;x_0,r)\big].
        \end{align*}
    \end{lemma}
    \begin{proof}
        Let $d=r/2$ and $U(X)=v(x_0+dX)-c$. For
        $\psi\in C_c^\infty(B_2)$, we test the equation with
        $\varphi(x)=\psi((x-x_0)/d)$. In the weak formulation for $v$, the substitutions
        $x=x_0+dX$ and $y=x_0+dY$ give
        \[
            \iint_{\R^n\times\R^n}
            \frac{J_p(\delta U)\delta\psi}{|X-Y|^{n+sp}}\,\diff X\diff Y
            =d^{sp-n}\iint_{\R^n\times\R^n}
            \frac{J_p(\delta v)\delta\varphi}{|x-y|^{n+sp}}\,\diff x\diff y=0 .
        \]
        The same change of variables gives
        \[
            \int_{\R^n\setminus B_2}\frac{|U(Y)|^m}{|Y|^{n+sp}}\,\diff Y
            =d^{sp}\int_{\R^n\setminus B_r(x_0)}
            \frac{|v(y)-c|^m}{|y-x_0|^{n+sp}}\,\diff y
            =2^{-sp}\Tail_{m,sp}(v-c;x_0,r)^m .
        \]
        Since $p(1-s)<1<2$, we may apply Lemma~\ref{lem:fixed-radius-homogeneous-C1a}
        to $U$. The estimate follows from the scaling identities
        \[
            \|\nabla U\|_{L^\infty(B_1)}
            =d\|\nabla v\|_{L^\infty(B_d(x_0))},\qquad
            [\nabla U]_{C^{0,\alpha_0}(B_1)}
            =d^{1+\alpha_0}[\nabla v]_{C^{0,\alpha_0}(B_d(x_0))}.
        \]
    \end{proof}

    \subsection{The equation for the affine remainder}
The fundamental theorem of calculus yields a linear
    equation for the affine remainder.

    \begin{lemma}
        \label{lem:affine-linearization}
        Assume that $p>2$ and $sp>p-1$. Let $v\in W_{\mathrm{loc}}^{s,p}(B)
        \cap L_{sp}^{p-1}(\R^n)$
        be a local weak solution of $(-\Delta_p)^s v=0$ in $B$. For
        \[
            \ell(x):=b+a\cdot x,
            \qquad
            w:=v-\ell,
        \]
        we have
        \[
            w\in W_{\mathrm{loc}}^{s,p}(B)
            \cap L_{sp}^{p-1}(\R^n),
        \]
        and, for every $\varphi\in C_c^\infty(B)$,
        \begin{equation}\label{eq:affine-linearization}
            \iint_{\R^n\times\R^n}
            \frac{\mathbb A_{a,w}(x,y)\,\delta w(x,y)\,\delta\varphi(x,y)}
            {|x-y|^{n+sp}}\,\diff x\diff y=0,
        \end{equation}
        where
        \begin{equation*}
            \mathbb A_{a,w}(x,y)
            :=(p-1)\int_0^1
            |a\cdot(x-y)+t\delta w(x,y)|^{p-2}\,\diff t.
        \end{equation*}
        The integral in \eqref{eq:affine-linearization} converges absolutely, and
        \[
            \mathbb A_{a,w}(x,y)=\mathbb A_{a,w}(y,x)\ge0.
        \]
    \end{lemma}
    \begin{proof}
        We first verify that $\ell$ is a local weak solution in $B$.
        Its local Gagliardo seminorm is finite because $p-sp>0$, and its tail
        is finite because $sp-m=\beta>0$. Indeed, the corresponding radial integrals are
        \[
            \int_0^1 t^{p-sp}\,\frac{\diff t}{t}
            \quad\text{and}\quad
            \int_1^\infty t^{-\beta}\,\frac{\diff t}{t}.
        \]
        It follows that $w=v-\ell$ belongs to the same local Sobolev space and
        has finite tail.

        Choose an open set $U$ such that $\supp\varphi\Subset U\Subset B$. For
        $V=v$ or $V=\ell$, H\"older's inequality on $U\times U$ bounds the integral
        of the absolute value by $[V]_{W^{s,p}(U)}^m[\varphi]_{W^{s,p}(U)}$.
        For $x\in\supp\varphi$ and $y\notin U$, we have
        \[
            \frac{|J_p(\delta V)\delta\varphi|}{|x-y|^{n+sp}}
            \le C_{\varphi,U}
            \frac{|V(x)|^m+|V(y)|^m}{(1+|y|)^{n+sp}} .
        \]
        The right hand side is integrable by the tail assumption.
        By symmetry, the same estimate holds with the variables interchanged.
        Absolute convergence now allows us to pass to the limit in
        \[
            \iint_{|x-y|>\varepsilon}
            \frac{J_p(\delta\ell)\delta\varphi}{|x-y|^{n+sp}}\,\diff x\diff y
            =2\int_{\R^n}\varphi(x)\,\diff x
            \int_{|h|>\varepsilon}\frac{J_p(-a\cdot h)}{|h|^{n+sp}}\,\diff h=0,
        \]
        where the inner integral vanishes by oddness for every $\varepsilon>0$.

        We subtract the weak equation for $\ell$ from that for $v$. Since
        $J_p'(t)=(p-1)|t|^{p-2}$, the fundamental theorem of calculus gives
        \[
            J_p(\delta v)-J_p(\delta\ell)
            =\delta w\int_0^1 J_p'(\delta\ell+t\delta w)\,\diff t
            =\mathbb A_{a,w}(x,y)\delta w .
        \]
        Thus \eqref{eq:affine-linearization} follows by subtracting two
        absolutely convergent integrals.
        The coefficient is symmetric and nonnegative since $J_p'$ is even
        and nonnegative.
    \end{proof}

    \subsection{Comparison in \texorpdfstring{$L^{p-1}$}{L(p-1)}}

We use the same truncation here and in Lemma~\ref{lem:riesz-comparison}.
   \begin{lemma}\label{lem:mean-measure-comparison}
        Assume \eqref{eq:gradient-parameter-range}. Let
        $u\in W^{s,p}(\R^n)$ solve $(-\Delta_p)^su=\mu$ in $B_r(x_0)$,
        where $\mu$ is a finite signed Radon measure. Let $v$ be the
        fractional $p$-harmonic replacement of the solution in this ball
        and write $w=u-v$. Then
        \begin{equation}\label{eq:mean-measure-comparison}
            \frac1r\left(\fint_{B_r(x_0)}|w|^m\,\diff x\right)^{1/m}
            \le CD_\mu(x_0,r),\qquad m=p-1.
        \end{equation}
        Moreover, for $0<\rho\le r$,
        \begin{equation}\label{eq:mean-measure-comparison-small}
            \frac1\rho\left(\fint_{B_\rho(x_0)}|w|^m\,\diff x\right)^{1/m}
            +\frac1\rho\Tail_{m,sp}(w;x_0,\rho)
            \le C\left(\frac r\rho\right)^{1+n/m}D_\mu(x_0,r).
        \end{equation}
        The constants depend only on $n,p,s$.
    \end{lemma}
    \begin{proof}

        Write $B_t=B_t(x_0)$ and $M=|\mu|(B_r)$.
        For $k>0$, define
        \[
            S_k(t)=\max\{-1,\min\{1,t/k\}\}.
        \]
        Since $S_k$ is Lipschitz and vanishes at zero, $S_k(w)$ belongs to
        $X_0^{s,p}(B_r)=W_0^{s,p}(B_r)$. To estimate the measure term,
        choose $\varphi_i\in C_c^\infty(B_r)$ such that $|\varphi_i|\le1$ and
        $\varphi_i\to S_k(w)$ in $W^{s,p}(\R^n)$, as in Section~\ref{subsec:spaces}.
        Testing both equations with these functions and subtracting, we obtain
        \[
            \iint_{\R^n\times\R^n}
            \frac{[J_p(\delta u)-J_p(\delta v)]\,\delta\varphi_i}
            {|x-y|^{n+sp}}\,\diff x\diff y
            =\int_{B_r}\varphi_i\,\diff\mu\le M.
        \]
        By H\"older's inequality, replacing $\varphi_i$ by $S_k(w)$ on the left
        introduces an error bounded by
        \[
            \big([u]_{W^{s,p}(\R^n)}^m+[v]_{W^{s,p}(\R^n)}^m\big)
            [\varphi_i-S_k(w)]_{W^{s,p}(\R^n)}.
        \]
        This bound tends to zero. Passing to the limit on the left, we obtain
        \begin{equation}\label{eq:bounded-comparison-test}
            \iint_{\R^n\times\R^n}
            \frac{[J_p(\delta u)-J_p(\delta v)]\,\delta S_k(w)}
            {|x-y|^{n+sp}}\,\diff x\diff y\le M .
        \end{equation}
        We used only the uniform bound on the measure term.

        By monotonicity, each nonzero factor in the numerator has the sign
        of $\delta w$. The integrand is therefore nonnegative, so we may restrict
        the integral to $x\in B_r$ and $y\in B_{3r}\setminus B_{2r}$.
        Since the two solutions agree outside the ball, we have
        $\delta w=w(x)$ and $\delta S_k(w)=S_k(w(x))$ for these pairs. If $w(x)\ne0$, then \eqref{eq:pcoercive} gives
        \begin{align*}
            [J_p(\delta u)-J_p(\delta v)]S_k(w(x))
            &=[J_p(\delta u)-J_p(\delta v)]\delta w\,
                \frac{\min\{1,|w(x)|/k\}}{|w(x)|}\\
            &\ge c|w(x)|^m\min\{1,|w(x)|/k\}.
        \end{align*}
        The lower bound also holds when $w(x)=0$.
        Since $|x-y|\le4r$, integrating in $y$ gives
        \[
            c r^{-sp}\int_{B_r}|w|^m\min\{1,|w|/k\}\,\diff x\le M .
        \]
        We let $k\downarrow0$ and apply the monotone convergence theorem.
        Using $sp-m=\beta$, we obtain
        \[
            \frac1{r^m}\fint_{B_r}|w|^m\,\diff x
            \le C r^{sp-m-n}M=C D_\mu(x_0,r)^m.
        \]
        This proves \eqref{eq:mean-measure-comparison}. To obtain the estimate on smaller balls,
        recall that $w$ vanishes outside $B_r$. Thus for $0<\rho\le r$,
        \[
            \fint_{B_\rho}|w|^m\,\diff x+\Tail_{m,sp}(w;x_0,\rho)^m
            \le C\rho^{-n}\int_{B_r}|w|^m\,\diff x
            \le C\rho^{-n}r^{n+m}D_\mu(x_0,r)^m .
        \]
        Taking the $m$th root and dividing by $\rho$ gives
        \eqref{eq:mean-measure-comparison-small}.
    \end{proof}

    \section{Affine approximation for the homogeneous equation}\label{sec:affine-excess}

    We estimate $v-\ell$ uniformly in the slope of $\ell$.
    When the slope is large compared with the error of approximation,
    we normalize it to have length one. We then bound the remainder
    linearly in the mixed excess $\mathcal H$ defined below. This is the
    estimate we need in Section~\ref{sec:riesz}.

    \subsection{The affine excess and the two weights}

    For $u\in L^m_{sp}(\R^n)$ and $\ell_{a,b}(y)=b+a\cdot(y-x_0)$, we define
    \begin{equation}\label{eq:mean-affine-excess}
        \Psi_m(u;x_0,r)=\inf_{a\in\R^n,\,b\in\R}
        \mathcal D_m(u-\ell_{a,b};x_0,r),
    \end{equation}
    where $\mathcal D_m$ is given by \eqref{eq:data-affine}. We write
    $\mathcal D_\infty$ and $\Psi_\infty$ for the corresponding quantities
    obtained by replacing the local $L^m$ average with the essential supremum over
    $B_r(x_0)$. The tail remains unchanged. In particular, $\Psi_m\le\Psi_\infty$.

    We first show that both excesses admit minimizers.  \begin{lemma}\label{lem:affine-minimizer}
        If $u\in L^m_{sp}(\R^n)$, then the infimum in
        \eqref{eq:mean-affine-excess} is attained. The same holds for
        $\Psi_\infty$ if, in addition, $u\in L^\infty(B_r(x_0))$. Moreover, every
        affine function satisfies
        \begin{equation}\label{eq:mean-affine-norm}
            |b|+r|a|\le C(n,m)\left(\fint_{B_r(x_0)}|\ell_{a,b}|^m\,\diff x\right)^{1/m}.
        \end{equation}
    \end{lemma}
    \begin{proof}
        After the change of variables $x=x_0+rX$, \eqref{eq:mean-affine-norm}
        follows from the equivalence of norms on the finite-dimensional space of
        affine functions on $B_1$. Let $\ell_j=\ell_{a_j,b_j}$ be a minimizing
        sequence for $\Psi_q$, where $q=m$ or $\infty$. The preceding estimate and
        the triangle inequality give
        \[
            |b_j|+r|a_j|
            \le C\left(\fint_{B_r(x_0)}|u|^m\,\diff x\right)^{1/m}
            +Cr\mathcal D_q(u-\ell_j;x_0,r).
        \]
        Since the zero function is admissible, the right hand side is bounded.
        Passing to a subsequence, we may assume that $(a_j,b_j)\to(a,b)$. Thus
        $\ell_j\to\ell_{a,b}$ uniformly on $B_r(x_0)$ and pointwise on $\R^n$. The
        local norm therefore converges. Applying Fatou's lemma to the tail, we
        obtain $\mathcal D_q(u-\ell_{a,b};x_0,r)\le\Psi_q(u;x_0,r)$.
    \end{proof}

   For $0<\rho\le r$, we have
    \begin{equation}\label{eq:mean-radius-restriction}
        \mathcal D_m(g;x_0,\rho)\le C(r/\rho)^{1+n/m}\mathcal D_m(g;x_0,r).
    \end{equation}
    Indeed, the ratio $(r/\rho)^n$ of the volumes bounds the increase
    in the average of the $m$th power.
    Splitting the tail at radius $r$ gives
    \[
        \Tail_{m,sp}(g;x_0,\rho)^m
        \le C(r/\rho)^n\fint_{B_r(x_0)}|g|^m\,\diff y
        +(\rho/r)^{sp}\Tail_{m,sp}(g;x_0,r)^m.
    \]
    Taking the $m$th root and dividing by $\rho$ proves the claim.

    For $A>0$, let $g_{r,A}(X)=g(x_0+rX)/(rA)$. A change of variables in both
    terms of $\mathcal D_q$ gives
    $\mathcal D_q(g_{r,A};0,t)=A^{-1}\mathcal D_q(g;x_0,rt)$ for $q=m,\infty$.
    Since $(\ell_{a,b})_{r,A}(X)=b/(rA)+(a/A)\cdot X$ ranges over all affine
    functions as $(a,b)$ varies, we obtain
    \begin{equation}\label{eq:affine-excess-scaling}
        \Psi_q(u_{r,A};0,t)=A^{-1}\Psi_q(u;x_0,rt),\qquad q=m,\infty.
    \end{equation}
    The weak formulation shows that this rescaling and the addition of constants
    preserve the homogeneous equation.

    We write $\sigma=sp-p+2=1+\beta\in(1,2)$ and
    $\omega_\lambda(y)=(1+|y|)^{-n-\lambda}$ for $\lambda>0$. The linearized
    equation has order $\sigma$, while the tail in the original equation has
    exponent $sp$. Motivated by the two terms in
    \cite[(4.22)]{LiZhang2026}, we define the mixed excess
    \begin{equation}\label{eq:mixed-excess}
        \mathcal H(z):=\int_{\R^n}\bigl(|z|\omega_\sigma+|z|^m\omega_{sp}\bigr)\,\diff y.
    \end{equation}
    For $D=\mathcal D_m(z;0,1)$, we have
    \begin{equation}\label{eq:mixed-excess-conversion}
        cD^m\le\mathcal H(z)\le C(D+D^m).
    \end{equation}
    Indeed, $\omega_{sp}$ is comparable to one in $B_1$ and to $|y|^{-n-sp}$
    outside $B_1$. Hence the second term in the mixed excess is comparable to
    $D^m$. Since $m\sigma-sp=(m-1)\beta$, H\"older's inequality gives
    \[
        \int_{\R^n}|z|\omega_\sigma\,\diff y
        \le \left(\int_{\R^n}|z|^m\omega_{sp}\,\diff y\right)^{1/m}
        \left(\int_{\R^n}\omega_\beta\,\diff y\right)^{1-1/m}\le CD.
    \]

    \subsection{The linearized kernel}
For a unit slope $e$ and zero remainder,
    Lemma~\ref{lem:affine-linearization} gives the following model kernel.
    \begin{lemma}\label{lem:affine-model-kernel}
        For $e\in\mathbb S^{n-1}$, define
        \begin{equation}\label{eq:affine-model-kernel}
            K_e^0(x,y):=m\left|e\cdot\frac{x-y}{|x-y|}\right|^{m-1}|x-y|^{-n-\sigma}.
        \end{equation}
        Then $K_e^0\in\mathscr K(\sigma,\alpha;\lambda_0,\Lambda_0,1)$ for $0<\alpha\le1$,
        with $\lambda_0,\Lambda_0>0$ depending only on $n,p,s$.
    \end{lemma}
    \begin{proof}
        The kernel is an even function of $x-y$. Hence the left hand sides of
        \eqref{eq:linear-kernel-translation} and
        \eqref{eq:linear-kernel-almost-even} vanish. The upper bound
        \eqref{eq:linear-kernel-upper} follows by integrating $m|x-y|^{-n-\sigma}$
        over the annulus. For $|\xi|=1$, polar coordinates give
        \[
            \rho^{\sigma-2}\int_{B_\rho(x)}|\xi\cdot(x-y)|^2K_e^0(x,y)\,\diff y
            =\frac{m}{2-\sigma}\int_{\mathbb S^{n-1}}
            |e\cdot\omega|^{m-1}|\xi\cdot\omega|^2\,\diff\omega.
        \]
        The integrand is bounded by one and is positive outside the union of two
        equators. By dominated convergence, the integral depends continuously on
        $(e,\xi)$. It therefore has a positive minimum on
        $\mathbb S^{n-1}\times\mathbb S^{n-1}$. Homogeneity in $\xi$ gives
        \eqref{eq:linear-kernel-lower}.
    \end{proof}

In \cite[Lemmas~4.4 and~4.5]{LiZhang2026} we established
    these bounds for the model kernel and treated small perturbations
    of it. Here Lemma~\ref{lem:algebra} gives the lower bound for
    the kernel in Lemma~\ref{lem:affine-linearization} whenever the
    slope is bounded away from zero.
    To obtain the global upper bound and
    the continuity estimates required in Lemma~\ref{lem:fixed-radius-schauder}, we
    apply a cutoff to the remainder.

    \begin{lemma}\label{lem:global-kernel-extension}
        Let $D=B_{2/3}$, $1/2\le |a|\le2$, and $z\in C^{1,\alpha}(D)$ with
        $\|\nabla z\|_{C^{0,\alpha}(D)}\le M$, where $0<\alpha<1$.
        For $0<\eta\le\alpha\min\{1,p-2\}$, the kernel
        \[
            K(x,y)=\frac{\mathbb A_{a,z}(x,y)}{|x-y|^{n+sp}}
        \]
        extends from $B_{5/8}\times B_{5/8}$ to a kernel
        $\widetilde K\in\mathscr K(\sigma,\eta;\lambda_*,\Lambda_*,M_*)$ such that
        $\widetilde K(x,y)\le C|x-y|^{-n-\sigma}$ for $x\ne y$. The constants
        depend only on $n,p,s,\alpha,M$.
    \end{lemma}
    \begin{proof}
        Choose $\chi\in C_c^\infty(D)$ with $\chi=1$ on $B_{5/8}$ and extend
        $\zeta=\chi(z-z(0))$ by zero outside $D$. Since $|z(x)-z(0)|\le M|x|$ in
        $D$ and $\supp\chi\Subset D$, we have
        $\|\nabla\zeta\|_{C^{0,\alpha}(\R^n)}\le CM$. Define $\widetilde K$ by
        replacing $z$ with $\zeta$ in $K$. This kernel is symmetric and agrees
        with $K$ on $B_{5/8}\times B_{5/8}$ because $\delta\zeta=\delta z$ there.

        Write $t_0=a\cdot(x-y)$, $h_0=\delta\zeta(x,y)$ and $e=a/|a|$. If
        $h_0\ne0$, Lemma~\ref{lem:algebra} gives
        \[
            \mathbb A_{a,\zeta}(x,y)
            =\frac{[J_p(t_0+h_0)-J_p(t_0)]h_0}{|h_0|^2}
            \ge c(|t_0+h_0|+|t_0|)^{p-2}\ge c|t_0|^{p-2}.
        \]
        For $h_0=0$, the integral formula gives $\mathbb A_{a,\zeta}(x,y)=m|t_0|^{p-2}$.
        Thus \eqref{eq:affine-model-kernel} and $|a|\ge1/2$ give
        \[
            \widetilde K(x,y)\ge c|a|^{p-2}K_e^0(x,y)\ge c K_e^0(x,y).
        \]
        Lemma~\ref{lem:affine-model-kernel} now yields \eqref{eq:linear-kernel-lower}.

        For $\omega=(x-y)/|x-y|$, write
        \[
            b(x,y)=\frac{\delta\zeta(x,y)}{|x-y|}
            =\int_0^1\nabla\zeta(y+t(x-y))\cdot\omega\,\diff t .
        \]
        Then $|b|\le CM$ and
        $|b(x+h,y+h)-b(x,y)|\le CM\min\{|h|^\alpha,1\}$.
        Since $\sigma=sp-(p-2)$,
        \[
            |x-y|^{n+\sigma}\widetilde K(x,y)
            =m\int_0^1 |a\cdot\omega+t b(x,y)|^{p-2}\,\diff t .
        \]
        This proves the pointwise upper bound. Translating both variables by the
        same vector leaves $\omega$ unchanged. Moreover, $t\mapsto |t|^{p-2}$ is
        H\"older continuous on bounded intervals with exponent
        $\kappa=\min\{1,p-2\}$. Thus
        \[
            |\widetilde K(x+h,y+h)-\widetilde K(x,y)|
            \le C\min\{|h|^{\alpha\kappa},1\}|x-y|^{-n-\sigma}
            \le C|h|^\eta |x-y|^{-n-\sigma}.
        \]
        Translating the pair $(x-h,x)$ by $h\ne0$ and using symmetry, we obtain
        \[
            |\widetilde K(x,x+h)-\widetilde K(x,x-h)|
            \le C|h|^{\eta-n-\sigma}.
        \]
        Integrating these bounds over annuli proves
        \eqref{eq:linear-kernel-upper}, \eqref{eq:linear-kernel-translation}
        and \eqref{eq:linear-kernel-almost-even}.
    \end{proof}

    \subsection{Decay of the mixed excess}

We first obtain the regularity needed for the coefficients of the
    linearized equation. To bound $v-c$ in $L^\infty$, we use the
    interpolation argument leading to \cite[(4.40)]{LiZhang2026}.

    \begin{lemma}\label{lem:homogeneous-mean-interior}
        There exists $\alpha_0\in(0,1)$, depending only on $n,p,s$, such that
        every local weak solution $v$ of $(-\Delta_p)^s v=0$ in $B_1$ satisfies
        \begin{equation}\label{eq:homogeneous-mean-interior}
            \|v-c\|_{C^{1,\alpha_0}(B_{3/4})}\le C\mathcal D_m(v-c;0,1)
            \qquad(c\in\R).
        \end{equation}
    \end{lemma}
    \begin{proof}
        Write $w=v-c$, $D=\mathcal D_m(w;0,1)$ and $M(t)=\|w\|_{L^\infty(B_t)}$.
        For harmonic replacements, Lemma~\ref{lem:local-boundedness} applied on
        interior balls gives $M(t)<\infty$ for $t<1$. For general local solutions, the density argument after
        Definition~\ref{def:local-weak} allows the compactly supported
        $W^{s,p}$ test functions of
        \cite[Definition~2.9]{BrascoLindgrenSchikorra2018}. The same bound then
        follows from
        \cite[Theorem~3.2 and Remark~3.3]{BrascoLindgrenSchikorra2018} with zero
        datum.
        Fix $7/8\le t<T\le15/16$ and let $d=(T-t)/2$. For $x\in B_t$, we have
        $B_d(x)\subset B_T$ and $|y-x|\ge |y|/16$ outside $B_1$. Hence
        \[
            \Tail_{m,sp}(w;x,d)^m
            \le d^{-n}\int_{B_1}|w|^m\,\diff y
            +Cd^{sp}\int_{\R^n\setminus B_1}\frac{|w(y)|^m}{|y|^{n+sp}}\,\diff y
            \le Cd^{-n}D^m.
        \]
        Lemma~\ref{lem:homogeneous-C1a} on $B_d(x)$ yields
        \[
            d\|\nabla w\|_{L^\infty(B_{d/2}(x))}
            \le C\big(M(T)+d^{-n/m}D\big).
        \]
        To eliminate $M(T)$ from the estimate, we average over $B_{\delta d}(x)$
        with $0<\delta<1/2$. This gives
        \[
            |w(x)|\le \fint_{B_{\delta d}(x)}|w|\,\diff y
            +\delta d\|\nabla w\|_{L^\infty(B_{d/2}(x))}
            \le C(\delta d)^{-n/m}D+C\delta M(T).
        \]
        Choose $\tau>0$ so that $\tau 2^{n/m}<1$ and then choose $\delta$ so that
        $C\delta\le\tau$. Taking the supremum over $x$ gives
        $M(t)\le\tau M(T)+C_\tau(T-t)^{-n/m}D$. Iterating this inequality at the
        radii $t_j=15/16-2^{-j}/16$, we obtain
        \[
            M(7/8)\le \tau^k M(15/16)
            +C_\tau D\sum_{j=0}^{k-1}(\tau 2^{n/m})^j.
        \]
        Letting $k\to\infty$, we obtain $M(7/8)\le CD$. We now use the same tail
        estimate and apply Lemma~\ref{lem:homogeneous-C1a} on balls of radius
        $1/16$ centered in $B_{3/4}$. This bounds the gradient and its H\"older
        seminorm on each concentric ball of radius $1/32$. For pairs of points at
        distance at least $1/32$, the gradient bound alone controls the H\"older
        quotient.
    \end{proof}

    \begin{lemma}\label{lem:riesz-homogeneous}
        Let $v$ be a local weak solution of $(-\Delta_p)^s v=0$ in $B_1$
        and let $\ell$ be affine with $1/2\le|\nabla\ell|\le2$.
        Write $z=v-\ell$ and assume $H=\mathcal H(z)\le1$.
        There exist $c_*\in(0,1)$, $0<\eta<\beta/m$ and $C\ge1$,
        depending only on $n,p,s$, such that
        \[
            \|z\|_{C^{1,\eta}(B_{c_*})}\le CH.
        \]
        Let $\ell'(x):=v(0)+\nabla v(0)\cdot x$. Then
        \[
        |\nabla\ell'-\nabla\ell|+|\ell'(0)-\ell(0)|\le CH.
        \]
        Moreover, for every $0<\theta<c_*/2$, we have
        \[
        \mathcal H\left(
        \frac{(v-\ell')(\theta\,\cdot)}{\theta}
        \right)
        \le C\bigl(\theta^\eta+\theta^{m\eta}+\theta^\beta\bigr)H.
        \]
    \end{lemma}
    \begin{proof}
        To obtain a $C^{1,\eta}$ estimate for $z$ that is linear in $H$,
        we localize the equation for $z$ and combine the Schauder estimate
        in Lemma~\ref{lem:fixed-radius-schauder} with an interpolation
        argument. We proceed in four steps.

        \emph{Step 1. The linearized equation for $z$.}
        Write $a=\nabla\ell$. By \eqref{eq:mixed-excess-conversion} and $sp>m$,
        \[
            \mathcal D_m(v-\ell(0);0,1)
            \le \mathcal D_m(z;0,1)+\mathcal D_m(a\cdot y;0,1)
            \le C(H^{1/m}+|a|)\le C.
        \]
        We apply \eqref{eq:homogeneous-mean-interior} with $c=\ell(0)$ and
        subtract $a\cdot y$ to obtain $\|z\|_{C^{1,\alpha_0}(B_{3/4})}\le C$.
        By Lemma~\ref{lem:affine-linearization},
        \[
            \mathcal E_K(z,\varphi)=0\quad(\varphi\in C_c^\infty(B_1)),
            \qquad K(x,y)=\frac{\mathbb A_{a,z}(x,y)}{|x-y|^{n+sp}}.
        \]
        Choose $\eta=\tfrac12\min\{\alpha_0,(p-2)\alpha_0,\beta/m\}$.
        Lemma~\ref{lem:global-kernel-extension} gives a kernel
        $\widetilde K\in\mathscr K(\sigma,\eta;\lambda_*,\Lambda_*,M_*)$ with
        constants depending only on $n,p,s$ such that
        \[
            \widetilde K=K\quad\text{on }B_{5/8}\times B_{5/8},
            \qquad 0\le\widetilde K(x,y)\le C|x-y|^{-n-\sigma}.
        \]

        \emph{Step 2. Localization and a bound for the right-hand side.}
        Let $M(T)=\|z\|_{L^\infty(B_T)}$ for $0<T\le1/2$. Fix a ball
        $B_{2d}(x)\subset B_T$ and choose $0\le\chi\le1$ in
        $C_c^\infty(B_{2d}(x))$ with $\chi=1$ on $B_d(x)$. Write $Z=\chi z$. For
        $\varphi\in C_c^\infty(B_{d/2}(x))$, the contributions to
        $\mathcal E_{\widetilde K}(Z,\varphi)-\mathcal E_K(z,\varphi)$ from
        $B_d(x)\times B_d(x)$ cancel. By symmetry, the remaining terms give
        $\mathcal L_{\widetilde K}Z=F$ in $B_{d/2}(x)$, where
        \[
            F(x')=2\int_{\R^n\setminus B_d(x)}
            \big[(z(x')-\chi(y)z(y))\widetilde K(x',y)
            -(z(x')-z(y))K(x',y)\big]\,\diff y.
        \]
        To justify this subtraction and estimate $F$, let $R=|x'-y|$ for
        $x'\in B_{d/2}(x)$ and $y\notin B_d(x)$. The formula for $K$ gives
        \[
            K(x',y)\le C R^{-n-\sigma}
            +C|\delta z(x',y)|^{m-1}R^{-n-sp}.
        \]
        Thus the integrand is bounded in absolute value by
        \[
            C\big(M(T)+|z(y)|\big)R^{-n-\sigma}
            +C\big(M(T)^m+|z(y)|^m\big)R^{-n-sp}.
        \]
        Since $R\ge d/2$ and $|x'|\le1/2$, we have $1+|y|\le C R/d$. It follows
        that $R^{-n-\lambda}\le C d^{-n-\lambda}\omega_\lambda(y)$ for
        $\lambda=\sigma,sp$. Using $M(T)\le C$ from Step 1 and $\sigma<sp$, we see
        that the integral converges absolutely and that
        \[
            \|F\|_{L^\infty(B_{d/2}(x))}
            \le C d^{-n-sp}\big(M(T)+H\big).
        \]

        \emph{Step 3. A $C^{1,\eta}$ estimate linear in $H$.}
        We rescale the localized equation by setting
        $Z_d(X)=Z(x+dX)$ and
        $K_d(X,Y)=d^{n+\sigma}\widetilde K(x+dX,x+dY)$.
        A change of variables in the weak formulation gives
        \[
            \mathcal L_{K_d}Z_d=d^\sigma F(x+d\,\cdot)\quad\text{in }B_{1/2}.
        \]
        This rescaling preserves the ellipticity bounds and multiplies the
        constants in \eqref{eq:linear-kernel-translation} and
        \eqref{eq:linear-kernel-almost-even} by $d^\eta\le1$. By Step 1, $Z_d$ is
        Lipschitz and has compact support. Thus $Z_d\in\mathcal H_{K_d}(B_{1/2})$
        since $\sigma<2$. Moreover, the function is $C^{1,\eta}$ in $B_{1/2}$ and
        $n>\sigma>1+\eta$. Using the bound for $F$ from Step 2 to estimate
        the rescaled right-hand side in $L^{n/(\sigma-1-\eta)}(B_{1/2})$,
        we obtain from Lemma~\ref{lem:fixed-radius-schauder}
        \begin{align*}
            \|Z_d\|_{C^{1,\eta}(B_{1/4})}
            &\le C\big(M(T)+d^\sigma\|F\|_{L^\infty(B_{d/2}(x))}\big)\\
            &\le C d^{1-n-m}\big(M(T)+H\big).
        \end{align*}
        Scaling back and writing $N=n+m$, we obtain
        \[
            \|\nabla z\|_{L^\infty(B_{d/4}(x))}
            \le C d^{-N}\big(M(T)+H\big).
        \]

        To bound $M(1/4)$ in terms of $H$, let $1/4\le t<T\le1/2$,
        $x\in B_t$ and $d=(T-t)/2$. If $0<\delta<1/4$, then
        $\rho=\delta d^N$ is less than $d/4$. We average as in the proof of
        Lemma~\ref{lem:homogeneous-mean-interior} and use the weighted $L^1$ term
        in $\mathcal H$ to obtain
        \begin{align*}
            |z(x)|
            &\le \fint_{B_\rho(x)}|z|\,\diff y
            +\rho\|\nabla z\|_{L^\infty(B_{d/4}(x))}\\
            &\le C\delta^{-n}d^{-nN}H+C\delta\big(M(T)+H\big).
        \end{align*}
        Choose $\tau>0$ so that $\tau 2^{nN}<1$ and then choose $\delta$ so that
        $C\delta\le\tau$. Taking the supremum gives
        \[
            M(t)\le\tau M(T)+C_\tau(T-t)^{-nN}H.
        \]
        Iterating at the radii $t_j=1/2-2^{-j}/4$, we obtain
        $M(1/4)\le C_\tau H\sum_{j\ge0}(\tau 2^{nN})^j\le CH$, since
        $\tau^k M(1/2)\to0$. We now apply the estimate for $Z_d$ with $x=0$,
        $T=1/4$ and $d=1/8$ to conclude that
        \[
            \|z\|_{C^{1,\eta}(B_{c_*})}\le CH,\qquad c_*=1/32.
        \]

        \emph{Step 4. Decay of the mixed excess.}
        Since $\ell'(y)-\ell(y)=z(0)+\nabla z(0)\cdot y$, Step 3 gives the
        asserted bound on the coefficients. For $w=v-\ell'$, we also have
        \[
            |w(y)|\le CH|y|^{1+\eta}\quad (y\in B_{c_*}),
            \qquad \mathcal H(w)\le C(H+H^m)\le CH.
        \]
        For the second bound, we use $w=z-(\ell'-\ell)$. The first moment of
        $\omega_\sigma$ is finite, as is the moment of order $m$ of $\omega_{sp}$.

        For each of the pairs $(q,\lambda)=(1,\sigma)$ and $(m,sp)$, we have
        $\lambda-q=\beta$ and $q(1+\eta)<\lambda$. The local estimate therefore
        gives
        \[
            \int_{B_{c_*/\theta}}
            \left|\frac{w(\theta X)}{\theta}\right|^q\omega_\lambda(X)\,\diff X
            \le CH^q\theta^{q\eta}
            \int_{\R^n}|X|^{q(1+\eta)}\omega_\lambda(X)\,\diff X
            \le CH\theta^{q\eta}.
        \]
        On the complement, the change of variables $y=\theta X$ gives
        \[
            \int_{\R^n\setminus B_{c_*/\theta}}
            \left|\frac{w(\theta X)}{\theta}\right|^q\omega_\lambda(X)\,\diff X
            =\theta^{\lambda-q}\int_{\R^n\setminus B_{c_*}}
            \frac{|w(y)|^q}{(\theta+|y|)^{n+\lambda}}\,\diff y
            \le C\theta^\beta H.
        \]
        Adding these bounds for both pairs $(q,\lambda)$ proves the lemma.
    \end{proof}

    \subsection{Estimates independent of the affine slope}

  In \cite[Lemmas~4.7 and~4.8]{LiZhang2026} we proved decay of the
    affine excess with constants independent of the slope. Here we first
    estimate the remainder for an arbitrary affine function. When the slope
    is large relative to the error of approximation, the linear bound in $H$
    from Lemma~\ref{lem:riesz-homogeneous} cancels the factor introduced
    by the normalization.

    \begin{lemma}\label{lem:full-affine-decay-high}
        Let $v$ be a local weak solution of $(-\Delta_p)^s v=0$ in $B_r(x_0)$ and
        let $\ell$ be any affine function. Write $z=v-\ell$ and
        $E=\mathcal D_m(z;x_0,r)$. Let $\eta$ be as in
        Lemma~\ref{lem:riesz-homogeneous}. Then
        \begin{equation}\label{eq:homogeneous-fixed-affine-supremum}
            \frac1r\|z\|_{L^\infty(B_{r/2}(x_0))}
            +\|\nabla z\|_{L^\infty(B_{r/2}(x_0))}
            +r^\eta[\nabla z]_{C^{0,\eta}(B_{r/2}(x_0))}\le CE,
        \end{equation}
        where $C$ depends only on $n,p,s$.
    \end{lemma}
    \begin{proof}
        Replacing $v,\ell$ by $v_{r,1},\ell_{r,1}$ reduces the proof to the case
        $x_0=0$ and $r=1$ without changing $E$. If $E=0$, then $v=\ell$ almost
        everywhere and the estimate follows. Suppose $E>0$ and write
        $A=|\nabla\ell|$. We choose the constant $L\ge1$ below.

        If $A\le LE$, then the linear function $\ell-\ell(0)$ has finite tail, and
        hence
        \[
            \mathcal D_m(v-\ell(0);0,1)\le E+CA\le(1+CL)E.
        \]
        We apply Lemma~\ref{lem:homogeneous-mean-interior} to $v-\ell(0)$ and
        subtract $\ell-\ell(0)$. Since $\eta\le\alpha_0$, the $C^{1,\eta}$ norm of
        $z$ on $B_{1/2}$ is bounded by $C(1+L)E$.

        Suppose now that $A>LE$. Fix $\xi\in B_{1/2}$ and let $d=1/4$. The local
        $L^m$ integral over $B_d(\xi)$ is bounded by the integral over $B_1$.
        Since $|y-\xi|\ge |y|/2$ for $|y|\ge1$,
        \[
            \Tail_{m,sp}(z;\xi,d)^m
            \le d^{-n}\int_{B_1}|z|^m\,\diff y
            +Cd^{sp}\Tail_{m,sp}(z;0,1)^m\le CE^m.
        \]
        Thus $\mathcal D_m(z;\xi,d)\le CE$ uniformly in $\xi$. Define
        \[
            V(X)=\frac{v(\xi+dX)}{dA},\qquad
            P(X)=\frac{\ell(\xi+dX)}{dA}.
        \]
        Then $V$ is fractional $p$-harmonic in $B_1$, $|\nabla P|=1$, and
        $\mathcal D_m(V-P;0,1)\le CE/A$. By \eqref{eq:mixed-excess-conversion},
        \[
            \mathcal H(V-P)\le C\big[E/A+(E/A)^m\big]\le C_0E/A.
        \]
        Choosing $L=\max\{1,C_0\}$ gives $\mathcal H(V-P)\le1$, so
        Lemma~\ref{lem:riesz-homogeneous} gives
        $\|V-P\|_{C^{1,\eta}(B_{c_*})}\le CE/A$. Since $z(\xi+dX)=dA(V-P)(X)$, we
        obtain
        \[
            d^{-1}\|z\|_{L^\infty(B_{dc_*}(\xi))}
            +\|\nabla z\|_{L^\infty(B_{dc_*}(\xi))}
            +d^\eta[\nabla z]_{C^{0,\eta}(B_{dc_*}(\xi))}\le CE.
        \]
        This estimate controls the H\"older quotient for pairs of points in
        $B_{1/2}$ at distance less than $dc_*$. For all other pairs, the quotient
        is at most $2(dc_*)^{-\eta}\|\nabla z\|_{L^\infty(B_{1/2})}$. Since $d$
        and $c_*$ are fixed, the estimate follows on $B_{1/2}$. Scaling back gives
        \eqref{eq:homogeneous-fixed-affine-supremum}.
    \end{proof}

    \begin{lemma}\label{lem:mean-homogeneous-decay}
        If $v$ is a local weak solution of $(-\Delta_p)^s v=0$ in $B_r(x_0)$,
        then for $0<\rho\le r/16$,
        \begin{equation}\label{eq:mean-homogeneous-decay}
            \Psi_m(v;x_0,\rho)\le\Psi_\infty(v;x_0,\rho)
            \le C(\rho/r)^\eta\Psi_m(v;x_0,r).
        \end{equation}
        Here $C$ depends only on $n,p,s$, and $\eta$ is as in
        Lemma~\ref{lem:riesz-homogeneous}.
    \end{lemma}
    \begin{proof}
        By \eqref{eq:affine-excess-scaling}, we may assume that $x_0=0$ and $r=1$.
        Choose an affine function $\ell$ attaining the infimum $E=\Psi_m(v;0,1)$
        as in Lemma~\ref{lem:affine-minimizer}, and let
        $P(y)=v(0)+\nabla v(0)\cdot y$. Since $P-\ell$ is tangent to $v-\ell$ at
        the origin, Lemma~\ref{lem:full-affine-decay-high} gives
        \[
            |(P-\ell)(0)|+|\nabla(P-\ell)|\le CE,\qquad
            |v(y)-P(y)|\le CE|y|^{1+\eta}\quad (y\in B_{1/2}).
        \]
        Thus $\mathcal D_m(v-P;0,1)\le E+\mathcal D_m(P-\ell;0,1)\le CE$ since
        $sp>m$. Splitting the integral at radius one, we obtain
        \[
            \int_{\R^n\setminus B_{1/2}}\frac{|v(y)-P(y)|^m}{|y|^{n+sp}}\,\diff y
            \le C\int_{B_1}|v-P|^m\,\diff y+\Tail_{m,sp}(v-P;0,1)^m
            \le CE^m.
        \]
        We apply Lemma~\ref{lem:taylor-affine-tail} with $c=1/2$ and
        $\alpha=\eta$, which is possible since $m\eta<\beta$. This gives
        $\Psi_\infty(v;0,\rho)\le\mathcal D_\infty(v-P;0,\rho)
        \le C\rho^\eta E$
        for $0<\rho\le1/16$, as desired.
    \end{proof}

    \section{Affine approximation for measure data}\label{sec:riesz}

    Lemmas~\ref{lem:mean-homogeneous-decay} and~\ref{lem:mean-measure-comparison}
    give decay of the averaged excess with an error of order $D_\mu$.
    The Riesz potential controls only the sum of $D_\mu^m$ over geometric
    scales. Once the slope dominates the excess and the remaining contribution
    of the measure, we normalize by the length of the slope vector and keep
    this factor fixed at all smaller scales. The $L^1$ comparison estimate then
    gives an error linear in the mass of the rescaled measure.

    \subsection{An estimate independent of the slope}
We prove the recurrence of \cite[Lemma~5.2]{LiZhang2026} for
    every sufficiently small $\theta$, so that we can use the same
    $\theta$ in Lemma~\ref{lem:riesz-one-step}.

    \begin{lemma}\label{lem:mean-one-step}
        There exists $\theta_0\in(0,1/16)$, depending only on $n,p,s$, such that
        for every $0<\theta\le\theta_0$ and every SOLA $u$,
        \begin{equation}\label{eq:mean-one-step}
            \Psi_m(u;x_0,\theta r)\le\tfrac12\Psi_m(u;x_0,r)+C_\theta D_\mu(x_0,2r)
        \end{equation}
        whenever $B_{2r}(x_0)\Subset\Omega$. Here $C_\theta=C(n,p,s,\theta)$.
    \end{lemma}

    \begin{proof}
        Let $u_i,\mu_i$ be as in Definition~\ref{def:sola}, and let $v_i$ be the
        harmonic replacement of $u_i$ in $B_r(x_0)$. For any
        $U,V\in L^m_{sp}(\R^n)$, the triangle inequality gives
        $\Psi_m(U;x_0,\rho)\le\mathcal D_m(U-V;x_0,\rho)+\Psi_m(V;x_0,\rho)$.
        Interchanging $U$ and $V$, we obtain
        \[
            |\Psi_m(U;x_0,\rho)-\Psi_m(V;x_0,\rho)|
            \le\mathcal D_m(U-V;x_0,\rho).
        \]
        We apply this estimate at the radii $\theta r$ and $r$. For
        $0<\theta\le1/16$, we combine it with \eqref{eq:mean-homogeneous-decay}
        and \eqref{eq:mean-measure-comparison-small} to obtain
        \begin{align*}
            \Psi_m(u_i;x_0,\theta r)
            &\le C\theta^\eta\Psi_m(v_i;x_0,r)
                +\mathcal D_m(u_i-v_i;x_0,\theta r)\\
            &\le C\theta^\eta\Psi_m(u_i;x_0,r)
                +C\theta^{-1-n/m}D_{\mu_i}(x_0,r).
        \end{align*}
        Choose $\theta_0<1/16$ so that $C\theta_0^\eta\le1/2$.

        For fixed $\rho>0$, the kernel in the tail is bounded by $\rho^{-n-sp}$ on
        $\R^n\setminus B_\rho(x_0)$. Thus \eqref{eq:sola-tail-class} gives
        \[
            \mathcal D_m(u_i-u;x_0,\rho)
            \le C\rho^{-1-n/m}\|u_i-u\|_{L^m(\R^n)}\longrightarrow0 .
        \]
        Hence the excess converges at both radii. For the measure term, we use
        \eqref{eq:sola-measure-control} and enlarge the ball to include any mass
        on its boundary. This gives
        \[
            \limsup_{i\to\infty} D_{\mu_i}(x_0,r)
            \le\left(\frac{|\mu|(\overline B_r(x_0))}{r^{n-\beta}}\right)^{1/m}
            \le 2^{(n-\beta)/m}D_\mu(x_0,2r).
        \]
        Taking the upper limit proves \eqref{eq:mean-one-step}.
    \end{proof}

    \subsection{Comparison in \texorpdfstring{$L^1$}{L1} at a nonzero slope}

    Let $U\in W^{s,p}(\R^n)$ solve $(-\Delta_p)^s U=\nu$ in $B_1$ with smooth
    datum, and let $v$ be its harmonic replacement in this ball. Given an affine
    function $\ell$ with slope $a$ satisfying $1/2\le |a|\le 2$, write
    \[
        E=\mathcal H(U-\ell),\qquad b=|\nu|(B_1).
    \]
    Lemma~\ref{lem:mean-measure-comparison} gives
    $\int_{B_1}|U-v|^m\,\diff x\le Cb$. To prove the corresponding $L^1$
    estimate, we compare the values of $U$ on two balls outside $B_1$.

    \begin{lemma}\label{lem:riesz-comparison}
        If $E\le\varepsilon_0(n,p,s)$, then
        \[
            \int_{B_1}\bigl(|U-v|+|U-v|^m\bigr)\,\diff x\le Cb,\qquad
            \mathcal H(v-\ell)\le C(E+b).
        \]
    \end{lemma}

    \begin{proof}
        Write $e=a/|a|$ and let
        \[
            B^\pm=B_{1/8}(\pm 5e/2),\qquad
            G_\pm=\{y\in B^\pm:|U(y)-\ell(y)|\le1/8\}.
        \]
        Since $\omega_\sigma$ is bounded below on $B_3$,
        \[
            |B^\pm\setminus G_\pm|
            \le 8\int_{B^\pm}|U-\ell|\,\diff y\le CE .
        \]
        Choose $\varepsilon_0$ small enough that $|G_\pm|\ge |B_{1/8}|/2$. For
        every $y_\pm\in G_\pm$, we have
        \[
            U(y_+)-U(y_-)
            \ge a\cdot(y_+-y_-)-\tfrac14
            \ge (5-\tfrac14)|a|-\tfrac14>1.
        \]
        Thus for almost every $x\in B_1$, we can choose one of the sets $G_\pm$ so
        that every $y$ in this set satisfies $|U(x)-U(y)|\ge1/2$.

        Let $w=U-v$ and $S_k(t)=\max\{-1,\min\{1,t/k\}\}$ for $k>0$.
        Since the integrand in \eqref{eq:bounded-comparison-test} is nonnegative,
        we may restrict the integral to $B_1\times(G_+\cup G_-)$. For these pairs,
        $w(y)=0$. Writing $A=U(x)-U(y)$ and $B=v(x)-U(y)$, we have $A-B=w(x)$.
        Lemma~\ref{lem:algebra} gives
        \[
            [J_p(A)-J_p(B)]S_k(w(x))
            \ge c(|A|+|B|)^{m-1}|w(x)|\min\{1,|w(x)|/k\}.
        \]
        Here we used $S_k(w)=w\min\{1,|w|/k\}/|w|$ for $w\ne0$. The inequality is
        immediate when $w=0$. On the set chosen for $x$, we have
        \[
            |A|+|B|\ge\max\{1/2,|w(x)|\},\qquad |x-y|\le4.
        \]
        In particular,
        $(|A|+|B|)^{m-1}|w(x)|\ge c(|w(x)|+|w(x)|^m)$.
        The chosen set has measure at least $|B_{1/8}|/2$. Integrating first in
        $y$ and then in $x$ gives
        \[
            c\int_{B_1}(|w|+|w|^m)\min\{1,|w|/k\}\,\diff x\le b .
        \]
        As $k\downarrow0$, monotone convergence gives the first estimate. Since
        $w=0$ outside $B_1$ and both weights are bounded by one, we have
        $\mathcal H(w)\le Cb$. The second estimate follows from $v-\ell=U-\ell-w$
        and the inequality $|h+t|^m\le2^{m-1}(|h|^m+|t|^m)$.
    \end{proof}

    \subsection{Decay at a nonzero slope and passage to SOLA}

    Fix a center $x_0$. For $A,r>0$ and an affine function $\ell$, write
    \[
        E_A(u;\ell,r)=
        \mathcal H\!\left(\frac{(u-\ell)(x_0+r\,\cdot)}{rA}\right),\qquad
        q(r)=\frac{|\mu|(B_{2r}(x_0))}{r^{n-\beta}} .
    \]
    \begin{lemma}[Decay at a nonzero slope]\label{lem:riesz-one-step}
        There exist $\bar\theta\in(0,1/4)$, $\varepsilon_*>0$ and $C\ge1$,
        depending only on $n,p,s$, with the following property. For each
        $0<\theta\le\bar\theta$, there exists $C_\theta=C(n,p,s,\theta)$ such that
        if $u$ is a SOLA, $B_{2r}(x_0)\Subset\Omega$ and
        \[
            A/2\le|\nabla\ell|\le2A,\qquad E_A(u;\ell,r)+q(r)/A^m\le\varepsilon_*,
        \]
        then there exists an affine function $\ell'$ satisfying
        \begin{align}
            E_A(u;\ell',\theta r)
            &\le \tfrac12 E_A(u;\ell,r)+C_\theta q(r)/A^m,
            \label{eq:riesz-contract}\\
            |\nabla\ell'-\nabla\ell|+\frac{|\ell'(x_0)-\ell(x_0)|}{r}
            &\le CA(E_A(u;\ell,r)+q(r)/A^m).
            \label{eq:riesz-move}
        \end{align}
        We use the same normalization $A$ at both scales. The threshold and the
        constants are independent of $A,x_0,r$ and $\ell$.
    \end{lemma}

    \begin{proof}
        We combine Lemmas~\ref{lem:riesz-comparison} and~\ref{lem:riesz-homogeneous}
        to prove the estimates for the rescaled energy approximations.
        We then pass to the limit.

        \emph{Step 1. Rescaling the approximations.}
        For $u_i,\mu_i$ as in Definition~\ref{def:sola}, let
        \[
            U_i(y)=\frac{u_i(x_0+ry)}{rA},\qquad
            P(y)=\frac{\ell(x_0+ry)}{rA}.
        \]
        Then $1/2\le|\nabla P|\le2$. We test the equation for $u_i$ with
        $\varphi((\,\cdot\,-x_0)/r)$ and change variables in the double integral.
        This gives the factor $(rA)^m r^{n-sp}=A^m r^{n-\beta}$. Hence
        $(-\Delta_p)^s U_i=\nu_i$ in $B_1$, where
        \[
            \int_{B_1}\varphi\,\diff\nu_i
            =\frac{r^{\beta-n}}{A^m}
            \int_{B_r(x_0)}\varphi\left(\frac{x-x_0}{r}\right)\,\diff\mu_i(x)
            \qquad(\varphi\in C_c^\infty(B_1)).
        \]
        Write
        \[
            E_i=\mathcal H(U_i-P),\qquad
            b_i=|\nu_i|(B_1)=\frac{|\mu_i|(B_r(x_0))}{A^m r^{n-\beta}}.
        \]
        For fixed $r,A$, the rescaled approximations converge strongly in
        $L^m(\omega_{sp}\,\diff y)$ by \eqref{eq:sola-tail-class}. They also
        converge in $L^1(\omega_\sigma\,\diff y)$. Indeed, H\"older's inequality
        and the identity
        $\omega_\sigma^{m/(m-1)}\omega_{sp}^{-1/(m-1)}=\omega_\beta$ give
        \[
            \int_{\R^n}|g|\omega_\sigma\,\diff y
            \le\left(\int_{\R^n}|g|^m\omega_{sp}\,\diff y\right)^{1/m}
            \left(\int_{\R^n}\omega_\beta\,\diff y\right)^{1-1/m}.
        \]
        Combining convergence in both spaces with \eqref{eq:sola-measure-control},
        we obtain
        \[
            E_i\longrightarrow E_A(u;\ell,r),\qquad
            \limsup_{i\to\infty}b_i
            \le\frac{|\mu|(\overline B_r(x_0))}{A^m r^{n-\beta}}
            \le\frac{q(r)}{A^m}.
        \]

        \emph{Step 2. Comparison and decay.}
        Let $C_0$ be the constant in the second estimate of
        Lemma~\ref{lem:riesz-comparison}. Choose
        \[
            \delta=\min\{\varepsilon_0,1/C_0\},\qquad
            \varepsilon_*=\delta/2 .
        \]
        By Step 1 and the smallness assumption, $E_i+b_i\le\delta$ for all
        sufficiently large $i$. Let $v_i$ be the harmonic replacement of $U_i$ in
        $B_1$ and write $w_i=U_i-v_i$. Lemma~\ref{lem:riesz-comparison} gives
        \[
            \int_{B_1}(|w_i|+|w_i|^m)\,\diff y\le Cb_i,\qquad
            \mathcal H(v_i-P)\le C_0(E_i+b_i)\le1.
        \]
        The second bound allows us to apply Lemma~\ref{lem:riesz-homogeneous}
        to $v_i$ and $P$. Let $P_i(y)=v_i(0)+\nabla v_i(0)\cdot y$ and define
        \[
            \ell'_i(x)=rA P_i\!\left(\frac{x-x_0}{r}\right).
        \]
        The estimate for the coefficients gives
        \begin{align*}
            |\nabla\ell'_i-\nabla\ell|+\frac{|\ell'_i(x_0)-\ell(x_0)|}{r}
            &=A\bigl(|\nabla P_i-\nabla P|+|P_i(0)-P(0)|\bigr)\\
            &\le CA(E_i+b_i).
        \end{align*}
        Since $w_i=0$ outside $B_1$, a change of variables gives, for
        $0<\theta<1$,
        \[
            \mathcal H\!\left(\frac{w_i(\theta\,\cdot)}{\theta}\right)
            \le \theta^{-n-1}\int_{B_1}|w_i|\,\diff y
               +\theta^{-n-m}\int_{B_1}|w_i|^m\,\diff y
            \le C\theta^{-n-m}b_i .
        \]
        Writing $U_i-P_i=(v_i-P_i)+w_i$ and applying the decay estimate in
        Lemma~\ref{lem:riesz-homogeneous}, we obtain for $0<\theta<c_*/2$
        \begin{align*}
            E_A(u_i;\ell'_i,\theta r)
            &=\mathcal H\!\left(\frac{(U_i-P_i)(\theta\,\cdot)}{\theta}\right)\\
            &\le C_1(\theta^\eta+\theta^{m\eta}+\theta^\beta)(E_i+b_i)
                 +C\theta^{-n-m}b_i .
        \end{align*}
        Choose $\bar\theta<\min\{1/4,c_*/2\}$ so that
        $C_1(\bar\theta^\eta+\bar\theta^{m\eta}+\bar\theta^\beta)\le1/2$. Then for
        $0<\theta\le\bar\theta$, the right hand side is at most
        $E_i/2+C_\theta b_i$.

        \emph{Step 3. Passage to the limit.}
        By Step 2, $\nabla\ell'_i$ and $\ell'_i(x_0)$ are uniformly bounded.
        Passing to a subsequence, we obtain an affine function $\ell'$
        such that $\nabla\ell'_i\to\nabla\ell'$ and $\ell'_i(x_0)\to\ell'(x_0)$.
        For fixed $\theta,r,A$, the expression
        \[
            \frac{(\ell'_i-\ell')(x_0+\theta r y)}{\theta rA}
            =\frac{\ell'_i(x_0)-\ell'(x_0)}{\theta rA}
             +\frac{\nabla\ell'_i-\nabla\ell'}{A}\cdot y
        \]
        tends to zero in both weighted spaces of Step 1 since $\sigma>1$ and
        $sp>m$. Combining this with the convergence in Step 1 at radius $\theta r$
        gives $E_A(u_i;\ell'_i,\theta r)\to E_A(u;\ell',\theta r)$. Taking upper
        limits in the two estimates of Step 2 proves \eqref{eq:riesz-contract} and
        \eqref{eq:riesz-move}.
    \end{proof}

    \subsection{Selection of the slope}

    \begin{proposition}[Affine expansion and control of the slope]\label{prop:affine-limit}
        Let $u$ be a SOLA of \eqref{eq:main}. Suppose $B_{4r_0}(x_0)\Subset\Omega$ and
        $I=\mathbf I_\beta^{|\mu|}(x_0,4r_0)<\infty$. Then there is a unique affine function
        $\ell_*(y)=b_*+a_*\cdot(y-x_0)$ such that
        \begin{equation}\label{eq:riesz-mean-expansion}
            \lim_{r\downarrow0}\frac1r
            \left(\fint_{B_r(x_0)}|u-\ell_*|^m\,\diff x\right)^{1/m}
            =0.
        \end{equation}
        Moreover,
        \begin{equation}\label{eq:riesz-tail-expansion}
            \lim_{r\downarrow0}r^{-1}\Tail_{m,sp}(u-\ell_*;x_0,r)=0 .
        \end{equation}
        For every affine function $\ell$ with slope $a$, we have
        \begin{equation}\label{eq:arbitrary-affine-slope}
            |a_*-a|\le C\big[\mathcal D_m(u-\ell;x_0,r_0)+I^{1/m}\big],
            \qquad C=C(n,p,s).
        \end{equation}
    \end{proposition}

    \begin{proof}
        The main difficulty is to prove convergence of the slopes under
        the assumption $I<\infty$. We first show that the affine excess
        tends to zero. Depending on the size of the minimizing slopes,
        we either show that they tend to zero or use
        Lemma~\ref{lem:riesz-one-step} with a fixed normalization to construct
        a new sequence of affine functions with summable slope increments.

        \emph{Step 1. Decay of the affine excess.}
        Choose $\theta=\min\{\theta_0,\bar\theta\}$ as in
        Lemmas~\ref{lem:mean-one-step} and~\ref{lem:riesz-one-step}. With this
        choice, constants depending on $\theta$ depend only on $n,p,s$. For
        $j\ge0$, write
        \[
            r_j=r_0\theta^j,\qquad E_j=\Psi_m(u;x_0,r_j),\qquad
            q_j=\frac{|\mu|(B_{2r_j}(x_0))}{r_j^{n-\beta}} .
        \]
        Choose a minimizer $\ell_j(y)=b_j+a_j\cdot(y-x_0)$ for $E_j$ as in
        Lemma~\ref{lem:affine-minimizer}. Since the intervals $[2r_j,4r_j]$ are
        disjoint and the mass of a ball is nondecreasing in its radius, we have
        \begin{equation}\label{eq:riesz-dyadic-data}
            \frac{\log 2}{4^{n-\beta}}\sum_{j\ge0}q_j
            \le\sum_{j\ge0}\int_{2r_j}^{4r_j}
            \frac{|\mu|(B_t(x_0))}{t^{n-\beta}}\,\frac{\diff t}{t}
            \le I.
        \end{equation}
        Write $\Lambda=E_0+I^{1/m}$. Iterating \eqref{eq:mean-one-step} gives
        \[
            E_j\le 2^{-j}E_0+
            C\sum_{i=0}^{j-1}2^{-(j-1-i)}q_i^{1/m}\le C\Lambda .
        \]
        Since $q_j\to0$, we may take the upper limit in
        $E_{j+1}\le E_j/2+Cq_j^{1/m}$ to conclude that
        \begin{equation}\label{eq:initial-excess-decay}
            \sup_j E_j\le C\Lambda,\qquad E_j\longrightarrow0.
        \end{equation}
        On $B_{r_{j+1}}(x_0)$, the triangle inequality gives
        \[
            \left(\fint_{B_{r_{j+1}}(x_0)}|\ell_{j+1}-\ell_j|^m\,\diff y\right)^{1/m}
            \le r_{j+1}E_{j+1}+\theta^{-n/m}r_j E_j .
        \]
        Thus \eqref{eq:mean-affine-norm} implies
        \begin{equation}\label{eq:initial-affine-increments}
            |a_{j+1}-a_j|+r_j^{-1}|b_{j+1}-b_j|\le C(E_j+E_{j+1}).
        \end{equation}
        Thus $|a_{j+1}-a_j|\to0$. Since \eqref{eq:riesz-dyadic-data} does
        not imply $\sum_j q_j^{1/m}<\infty$, these estimates do not
        guarantee that the slope increments are summable.

        \emph{Step 2. Choice of the initial scale and normalization.}
        To apply Lemma~\ref{lem:riesz-one-step}, we look for a scale at which
        $|a_j|$ dominates both the excess and the remaining contribution
        of the measure. For $j\ge0$, define
        \[
            Q_j=\sum_{i\ge j}q_i,\qquad T_j=E_j+Q_j^{1/m}.
        \]
        By \eqref{eq:riesz-dyadic-data} and \eqref{eq:initial-excess-decay},
        $T_j\le C\Lambda$ and $T_j\to0$. For any affine function $L$ and any
        $A>0$, rescaling and \eqref{eq:mixed-excess-conversion} give
        \begin{equation}\label{eq:riesz-excess-conversion}
            c\left(\frac{D}{A}\right)^m\le E_A(u;L,r)
            \le C\left[\frac{D}{A}+\left(\frac{D}{A}\right)^m\right],
            \qquad D=\mathcal D_m(u-L;x_0,r).
        \end{equation}
        We construct affine approximations whose slopes converge to a vector $a_*$
        satisfying
        \begin{equation}\label{eq:riesz-slope-oscillation}
            |a_*-a_0|\le C\Lambda.
        \end{equation}

        Let $K\ge1$ depend only on $n,p,s$. We fix its value in Step 3. If
        $|a_j|\le KT_j$ for all $j$, then $a_j\to0$. We keep the minimizers
        $\ell_j$ and take $a_*=0$. In this case,
        \eqref{eq:riesz-slope-oscillation} follows from $|a_0|\le KT_0$.

        Otherwise, let $j$ be the first index such that $|a_j|>KT_j$. We fix
        $A=|a_j|$ for this and all smaller radii. Since $E_j/A<1/K$ and
        $Q_j^{1/m}/A<1/K$, \eqref{eq:riesz-excess-conversion} gives
        \[
            S_j:=E_A(u;\ell_j,r_j)+\frac{Q_j}{A^m}
            \le C(K^{-1}+K^{-m}).
        \]
        To bound the change in slope independently of $A$, we use
        \eqref{eq:riesz-excess-conversion} again. Since $m>1$,
        \begin{align*}
            A E_A(u;\ell_j,r_j)
            &\le C E_j\left[1+\left(\frac{E_j}{A}\right)^{m-1}\right]
            \le C E_j,\\
            \frac{Q_j}{A^{m-1}}
            &=Q_j^{1/m}\left(\frac{Q_j^{1/m}}{A}\right)^{m-1}
            \le Q_j^{1/m}.
        \end{align*}
        Hence $AS_j\le C(E_j+Q_j^{1/m})=CT_j$.
        If $j\ge1$, the choice of $j$ and \eqref{eq:initial-affine-increments}
        give
        \[
            |a_j-a_0|\le |a_j-a_{j-1}|+|a_{j-1}|+|a_0|
            \le C(E_j+E_{j-1})+K(T_{j-1}+T_0)\le CK\Lambda .
        \]
        This bound also holds for $j=0$.

        \emph{Step 3. Convergence of the slopes.}
        Keeping $A=|a_j|$ fixed, we show that the total change in slope
        from scale $r_j$ onwards is at most $CAS_j$. Start with $L_j=\ell_j$
        and write $H_i=E_A(u;L_i,r_i)$. Whenever
        Lemma~\ref{lem:riesz-one-step} applies at radius $r_i$ with $\ell=L_i$,
        let $L_{i+1}$ be the affine function given by the lemma and write
        \[
            d_i=|\nabla L_{i+1}-\nabla L_i|
                +r_i^{-1}|L_{i+1}(x_0)-L_i(x_0)|.
        \]
        By \eqref{eq:riesz-contract} and \eqref{eq:riesz-move},
        \[
            H_{i+1}\le\tfrac12 H_i+C_\theta q_i/A^m,\qquad
            d_i\le CA(H_i+q_i/A^m).
        \]
        To show that we can continue the construction, suppose the lemma applies
        for $j\le i\le N$. Summing the first inequality and absorbing half of the
        sum into the left hand side gives
        \[
            \sum_{i=j}^{N+1}H_i
            \le 2H_j+2C_\theta A^{-m}\sum_{i=j}^{N}q_i .
        \]
        We sum the second inequality and use this bound to obtain
        \[
            \sum_{i=j}^{N+1}H_i+A^{-1}\sum_{i=j}^N d_i\le C_1 S_j,
        \]
        where $C_1\ge1$ is independent of $K,j,A,N$.

        Choose $K=K(n,p,s)$ so large that the bound for $S_j$ in Step 2 gives
        \[
            C_1 S_j\le 1/4,\qquad (C_1+1)S_j\le\varepsilon_* .
        \]
        At $i=j$, both hypotheses hold since $|\nabla L_j|=A$ and
        $H_j+q_j/A^m\le S_j$. If both hypotheses hold for $j\le i\le N$, the
        preceding estimate gives
        \[
            |\nabla L_{N+1}-a_j|\le AC_1 S_j\le A/4,\qquad
            H_{N+1}+q_{N+1}/A^m\le(C_1+1)S_j\le\varepsilon_* .
        \]
        Hence $A/2\le|\nabla L_{N+1}|\le2A$ and both hypotheses hold at $i=N+1$.
        The induction is complete. Passing to the limit in the finite sums gives
        \[
            \sum_{i\ge j}H_i+A^{-1}\sum_{i\ge j}d_i\le C_1S_j.
        \]
        In particular, $H_i\to0$ and $\nabla L_i$ converges to a vector $a_*$ with
        $|a_*-a_j|\le C_1 AS_j\le CT_j\le C\Lambda$. Combining this with the bound
        for $|a_j-a_0|$ in Step 2 proves \eqref{eq:riesz-slope-oscillation}.

        \emph{Step 4. The limiting affine function.}
        If $|a_i|\le KT_i$ for all $i$, take $L_i=\ell_i$. Otherwise, use
        the affine functions constructed in Step 3 for $i\ge j$. Write
        $b'_i=L_i(x_0)$. In both cases we have
        \[
            \nabla L_i\to a_*,\qquad \mathcal D_m(u-L_i;x_0,r_i)\to0,\qquad
            r_i^{-1}|b'_{i+1}-b'_i|\to0 .
        \]
        For the minimizers, these conclusions follow from
        \eqref{eq:initial-excess-decay} and \eqref{eq:initial-affine-increments}
        together with the slope bound in Step 2. For the affine functions in Step
        3, the last two quantities are bounded by $CAH_i^{1/m}$ and $d_i$,
        respectively, by \eqref{eq:riesz-excess-conversion} and the definition of
        $d_i$.

        Since $r_{i+1}=\theta r_i$, the increments of $b'_i$ are summable. The
        sequence therefore converges to a limit $b_*$, and
        \[
            \frac{|b'_i-b_*|}{r_i}
            \le\sum_{k\ge i}\theta^{k-i}\frac{|b'_{k+1}-b'_k|}{r_k}
            \le\frac{1}{1-\theta}\sup_{k\ge i}
            \frac{|b'_{k+1}-b'_k|}{r_k}\longrightarrow0 .
        \]
        Let $\ell_*(y)=b_*+a_*\cdot(y-x_0)$. Since $sp>m$, scaling gives
        \[
            \mathcal D_m(L_i-\ell_*;x_0,r_i)
            \le C\bigl(r_i^{-1}|b'_i-b_*|+|\nabla L_i-a_*|\bigr)\to0 .
        \]
        If $r_{i+1}<r\le r_i$, the triangle inequality and
        \eqref{eq:mean-radius-restriction} give
        \[
            \mathcal D_m(u-\ell_*;x_0,r)
            \le C\theta^{-1-n/m}\mathcal D_m(u-\ell_*;x_0,r_i)\to0 .
        \]
        This proves \eqref{eq:riesz-mean-expansion} and
        \eqref{eq:riesz-tail-expansion}. If another affine function $\ell'$
        satisfies \eqref{eq:riesz-mean-expansion}, then applying
        \eqref{eq:mean-affine-norm} to the difference gives
        \[
            |\nabla\ell'-a_*|+\frac{|\ell'(x_0)-b_*|}{r}
            \le\frac Cr\left(\fint_{B_r(x_0)}|\ell'-\ell_*|^m\,\diff y\right)^{1/m}
            =o(1).
        \]
        This proves uniqueness.

        Finally, let $\ell$ be any affine function with slope $a$. Applying
        \eqref{eq:mean-affine-norm} on $B_{r_0}(x_0)$ gives
        \[
            |a-a_0|\le C\bigl[\mathcal D_m(u-\ell;x_0,r_0)+E_0\bigr]
            \le C\mathcal D_m(u-\ell;x_0,r_0).
        \]
        Combining this estimate with \eqref{eq:riesz-slope-oscillation}
        proves \eqref{eq:arbitrary-affine-slope}.
    \end{proof}

    By uniqueness, the limiting slope in \eqref{eq:arbitrary-affine-slope} is the
    same for every smaller initial radius. We use this observation below when
    estimating the gradients of the mollifications of $u$.

    \section{Weak gradients and the critical Lorentz exponent}\label{sec:mean-gradient}

    \subsection{Identification of the weak gradient}

    Suppose that $B_{2R}(x_0)\Subset\Omega$ and
    $\mathbf I_\beta^{|\mu|}(x_0,2R)<\infty$. Applying
    Proposition~\ref{prop:affine-limit} with $r_0=R/2$ gives
    \eqref{eq:riesz-mean-expansion}. We take $\ell\equiv(u)_{B_{2R}(x_0)}$ in
    \eqref{eq:arbitrary-affine-slope} and use \eqref{eq:mean-radius-restriction}
    to obtain
    \begin{equation}\label{eq:slope-first-bound}
        |a_*(x_0)|\le C\left[\mathcal A_m(u;x_0,2R)
        +\mathbf I_\beta^{|\mu|}(x_0,2R)^{1/m}\right].
    \end{equation}
The weak differentiability of SOLA was established in
    \cite[Lemma~5.5]{LiZhang2026}.
    To identify the limiting slope $a_*$ with the weak gradient, we show that
    the gradients of the mollifications converge to $a_*$ in $L^m_{\rm loc}$.

    \begin{lemma}\label{lem:sola-weak-gradient}
        Every SOLA of \eqref{eq:main} belongs to $W^{1,m}_{\mathrm{loc}}(\Omega)$
        and satisfies $\nabla u(x)=a_*(x)$ almost everywhere.
    \end{lemma}
    \begin{proof}
        For $T>0$, Tonelli's theorem applied to the zero extension of $|\mu|$
        gives
        \begin{equation}\label{eq:riesz-tonelli}
            \int_{\R^n}\mathbf I_\beta^{|\mu|}(x,T)\,\diff x
            =\int_0^T\frac{|B_t|\,|\mu|(\Omega)}{t^{n-\beta}}\,\frac{\diff t}{t}
            =\frac{|B_1|}{\beta}T^\beta|\mu|(\Omega).
        \end{equation}
        Applying this identity for positive integers $T$ and using monotonicity,
        we obtain finiteness at all finite radii for almost every $x\in\Omega$.

        Fix an open set $V\Subset\Omega$ and choose
        $4r_0<\dist(V,\partial\Omega)$. Let $r_j=r_0\theta^j$, where $\theta$ is
        as in the proof of Proposition~\ref{prop:affine-limit}. For each $x\in V$
        at which the potential is finite, choose a minimizing affine function
        $\ell_j$ at $(x,r_j)$. Write $a_j=\nabla\ell_j$ and
        $E_j(x)=\Psi_m(u;x,r_j)$.
        Fix a standard mollifier $\varphi\in C_c^\infty(B_1)$ and let
        $\varphi_r(y)=r^{-n}\varphi(y/r)$, $u_r=u*\varphi_r$. Since
        $\nabla(\ell_j*\varphi_{r_j})=a_j$, we have
        \begin{align*}
            |\nabla u_{r_j}(x)-a_j|
            &=\left|\int_{B_{r_j}(x)}(u-\ell_j)(y)
                \nabla\varphi_{r_j}(x-y)\,\diff y\right|\\
            &\le\frac{C}{r_j}
                \left(\fint_{B_{r_j}(x)}|u-\ell_j|^m\,\diff y\right)^{1/m}
            \le CE_j(x).
        \end{align*}
        By uniqueness of the affine expansion, the iteration starting at radius
        $r_j$ gives the same slope $a_*(x)$. Applying
        \eqref{eq:arbitrary-affine-slope} to $\ell_j$ and using the preceding
        estimate, we obtain
        \begin{equation}\label{eq:mollified-slope-local}
            |\nabla u_{r_j}(x)-a_*(x)|
            \le C\big[E_j(x)+\mathbf I_\beta^{|\mu|}(x,4r_j)^{1/m}\big].
        \end{equation}
        The first term tends to zero by \eqref{eq:initial-excess-decay}. The
        second tends to zero since the integral in \eqref{eq:riesz-potential} is
        finite. Thus $a_*$ is almost everywhere the pointwise limit of smooth
        functions. This argument does not require a measurable choice of
        minimizers.

        To pass to the limit, we need an integrable bound. By
        \eqref{eq:sola-tail-class}, $u\in L^m(\R^n)$. In particular,
        \[
            E_0(x)\le\mathcal D_m(u;x,r_0)
            \le Cr_0^{-1-n/m}\|u\|_{L^m(\R^n)},
        \]
        since the kernel in the tail is bounded by $r_0^{-n-sp}$ off $B_{r_0}(x)$.
        We use \eqref{eq:initial-excess-decay} in
        \eqref{eq:mollified-slope-local} and take $\ell=0$ at radius $r_0$ in
        \eqref{eq:arbitrary-affine-slope}. This gives
        \[
            \sup_j|\nabla u_{r_j}(x)|+|a_*(x)|
            \le C\left[r_0^{-1-n/m}\|u\|_{L^m(\R^n)}
            +\mathbf I_\beta^{|\mu|}(x,4r_0)^{1/m}\right].
        \]
        The right hand side belongs to $L^m(V)$ by \eqref{eq:riesz-tonelli}.
        Dominated convergence now gives $\nabla u_{r_j}\to a_*$ in $L^m(V)$.
        Since $u_{r_j}\to u$ in $L^m(V)$, we obtain for every
        $\psi\in C_c^\infty(V)$
        \[
            \int_V u\nabla\psi\,\diff x
            =-\lim_{j\to\infty}\int_V\psi\nabla u_{r_j}\,\diff x
            =-\int_V\psi a_*\,\diff x .
        \]
        The conclusion follows since $V\Subset\Omega$ was arbitrary.
    \end{proof}

    \subsection{Pointwise oscillation estimates for the gradient}

    We now estimate $\nabla u-a$ for any fixed slope $a$. For a measurable vector
    field $G$ on a ball $B$, we write
    \[
        [G]_{q_\star,\infty;B}
        :=\sup_{\lambda>0}\lambda
        \left(\frac{|\{y\in B:|G(y)|>\lambda\}|}{|B|}\right)^{1/q_\star}
        =|B|^{-1/q_\star}\|G\|_{L^{q_\star,\infty}(B)}.
    \]

    \begin{proposition}\label{prop:weak-affine}
        Let $u$ be a SOLA of \eqref{eq:main}, where $\mu$ is a finite signed
        measure. For every ball $B_{5r}(x_0)\Subset\Omega$ and every affine
        function $\ell$ with slope $a$, we have
        \begin{equation}\label{eq:affine-weak-bound}
            [\nabla u-a]_{q_\star,\infty;B_r(x_0)}
            \le C\big[\mathcal D_m(u-\ell;x_0,2r)+D_\mu(x_0,5r)\big],
        \end{equation}
        where $C=C(n,p,s)$. In particular, $\nabla u\in L^{q_\star,\infty}_{\rm loc}(\Omega)$.
        If the Riesz potential is finite at $x_0$, then
        \[
            \lim_{r\downarrow0}[\nabla u-a_*]_{q_\star,\infty;B_r(x_0)}=0,
        \]
        where $a_*$ is the slope given by Proposition~\ref{prop:affine-limit}.
    \end{proposition}

    \begin{proof}
        To apply \eqref{eq:arbitrary-affine-slope} at points of $B_r(x_0)$,
        we first compare $\mathcal D_m$ at different centers.
        For $y\in B_r(x_0)$, the inclusion $B_r(y)\subset B_{2r}(x_0)$ gives
        \begin{equation}\label{eq:change-center-D}
            \mathcal D_m(g;y,r)\le C\mathcal D_m(g;x_0,2r).
        \end{equation}
        For the local term it suffices to compare volumes. For the tail we use $|z-y|\ge r$ on
        $B_{2r}(x_0)\setminus B_r(y)$ and $|z-y|\ge |z-x_0|/2$ outside
        $B_{2r}(x_0)$. This gives
        \[
            \Tail_{m,sp}(g;y,r)^m
            \le C\fint_{B_{2r}(x_0)}|g|^m\,\diff z
            +C\Tail_{m,sp}(g;x_0,2r)^m .
        \]
        Let $\nu=|\mu|\llcorner B_{5r}(x_0)$. Since
        $B_{4r}(y)\subset B_{5r}(x_0)$, we have
        $\mathbf I_\beta^{|\mu|}(y,4r)=\mathbf I_\beta^\nu(y,4r)$. By
        \eqref{eq:riesz-tonelli}, this potential is finite for almost every
        $y\in B_r(x_0)$. At each such point we apply
        \eqref{eq:arbitrary-affine-slope} with initial radius $r$. Combining the
        result with \eqref{eq:change-center-D} and
        Lemma~\ref{lem:sola-weak-gradient}, we obtain
        \begin{equation}\label{eq:local-affine-riesz}
            |\nabla u(y)-a|\le C\left[\mathcal D_m(u-\ell;x_0,2r)
            +\mathbf I_\beta^\nu(y,4r)^{1/m}\right]
            \quad\text{for a.e. }y\in B_r(x_0).
        \end{equation}

        We next estimate the distribution function of the potential term
        in \eqref{eq:local-affine-riesz}.
        Write $M=\nu(\R^n)$ and $\mathcal M\nu(y)=\sup_{t>0}t^{-n}\nu(B_t(y))$.
        We may assume that $M>0$, since otherwise the potential vanishes. Fix
        $T>0$. We bound the mass by $t^n\mathcal M\nu(y)$ for radii below $T$ and
        by $M$ for radii above $T$. Extending the integral to infinity, we obtain
        \[
            \mathbf I_\beta^\nu(y,4r)
            \le \frac{T^\beta}{\beta}\mathcal M\nu(y)+\frac{T^{\beta-n}}{n-\beta}M.
        \]
        We choose $T=(M/\mathcal M\nu(y))^{1/n}$ to balance the two terms
        when $\mathcal M\nu(y)<\infty$. This gives
        $\mathbf I_\beta^\nu(y,4r)\le CM^{\beta/n}(\mathcal M\nu(y))^{1-\beta/n}$.
        The weak $(1,1)$ estimate for the maximal function gives
        \begin{align*}
            |\{y:\mathbf I_\beta^\nu(y,4r)^{1/m}>\lambda\}|
            &\le |\{y:\mathcal M\nu(y)>c\lambda^{q_\star}M^{-\beta/(n-\beta)}\}|\\
            &\le C M^{n/(n-\beta)}\lambda^{-q_\star}
            \qquad(\lambda>0).
        \end{align*}
        As $n/q_\star=(n-\beta)/m$, it follows that
        \[
            \big[(\mathbf I_\beta^\nu(\,\cdot\,,4r))^{1/m}\big]_{q_\star,\infty;B_r(x_0)}
            \le C r^{-(n-\beta)/m}M^{1/m}\le C D_\mu(x_0,5r).
        \]
        Combining this estimate with \eqref{eq:local-affine-riesz} proves
        \eqref{eq:affine-weak-bound}. Taking $\ell=0$ gives
        $\nabla u\in L^{q_\star,\infty}_{\rm loc}(\Omega)$.

        Suppose now that the Riesz potential is finite at $x_0$.
        We take $\ell=\ell_*$ in \eqref{eq:affine-weak-bound}.
        The first term on the right tends to zero by
        \eqref{eq:riesz-mean-expansion} and \eqref{eq:riesz-tail-expansion}.
        For the second term, the monotonicity of $t\mapsto|\mu|(B_t(x_0))$ gives
        \begin{equation}\label{eq:vanishing-mass-riesz}
            D_\mu(x_0,5r)^m\le C\int_{5r}^{10r}
            \frac{|\mu|(B_t(x_0))}{t^{n-\beta}}\,\frac{\diff t}{t}\longrightarrow0.
        \end{equation}
        The limit follows from the finiteness of the potential at $x_0$.
    \end{proof}

    \begin{proof}[Proof of the Lebesgue point assertion in Theorem~\ref{thm:riesz-gradient}]
        Let $1\le k<q_\star$ and $H=[G]_{q_\star,\infty;B}$. If $0<H<\infty$, we
        split the integral of the distribution function at this level and obtain
        \[
            \fint_B |G|^k\,\diff y
            \le k\int_0^H\lambda^{k-1}\,\diff\lambda
            +kH^{q_\star}\int_H^\infty\lambda^{k-1-q_\star}\,\diff\lambda
            =\frac{q_\star}{q_\star-k}H^k .
        \]
        The estimate also holds when $H=0$. Now take $B=B_r(x_0)$ and
        $G=\nabla u-a_*$. By Proposition~\ref{prop:weak-affine}, $H\to0$, which
        proves \eqref{eq:riesz-lebesgue}. In particular, the averages of
        $\nabla u$ converge to $a_*$. For the representative defined by these
        limits, \eqref{eq:slope-first-bound} gives
        \eqref{eq:riesz-gradient-bound}.
    \end{proof}

    To deduce classical differentiability from \eqref{eq:riesz-lebesgue},
    suppose that
    $\nabla u\in L^k_{\rm loc}(U)$ for some $k>n$ on an open set
    $U\subset\Omega$. Then $u\in W^{1,k}_{\rm loc}(U)$. Indeed, for every ball
    $B\Subset U$, Poincar\'e's inequality gives
    \[
        \|u_\rho\|_{L^k(B)}
        \le |B|^{1/k}|(u_\rho)_B|
        +C_k\operatorname{diam}(B)\|\nabla u_\rho\|_{L^k(B)} .
    \]
    The averages are bounded by Fubini's theorem and local integrability. Since
    $\nabla u_\rho=(\nabla u)*\varphi_\rho$ on $B$ for small $\rho$, the gradient
    norms remain bounded as $\rho\downarrow0$. Fatou's lemma now gives
    $u\in L^k(B)$. We use the continuous representative given by Morrey's
    inequality and write $z=u-\ell_*$ and $B_r=B_r(x_0)\Subset U$. Applying
    Morrey's inequality on this ball gives
    \begin{equation}\label{eq:morrey-affine-transfer}
        \frac{\|z\|_{L^\infty(B_{r/2})}}{r}
        \le \frac{|(z)_{B_r}|}{r}
        +C_k\left(\fint_{B_r}|\nabla u-a_*|^k\,\diff x\right)^{1/k}.
    \end{equation}
    Assume \eqref{eq:riesz-mean-expansion} and \eqref{eq:riesz-lebesgue}
    for this $k$. The first term tends to zero by the affine expansion and
    H\"older's inequality, and the second by \eqref{eq:riesz-lebesgue}.
    Evaluating at the center gives
    $u(x_0)=b_*$. Taking $r=3|x-x_0|$ then yields $|u(x)-\ell_*(x)|=o(|x-x_0|)$.

    \begin{proof}[Completion of the proof of Theorem~\ref{thm:riesz-gradient}]
        Since $sp=m+\beta$, we have $q_\star>n$ precisely when $sp>n$.
        In this case, choose $n<k<q_\star$. Proposition~\ref{prop:weak-affine}
        and the preceding distribution estimate give
        $\nabla u\in L^k_{\rm loc}(\Omega)$. Differentiability follows from
        \eqref{eq:morrey-affine-transfer}.
    \end{proof}

    \subsection{Gradient continuity at the critical Lorentz exponent}

    We first give a criterion for general measures. For densities in
    $L^{Q,1}_{\rm loc}(\Omega)$, the required uniform convergence
    follows from the rearrangement inequality.

    \begin{corollary}[Continuity of the gradient]
        \label{cor:riesz-continuity}
        Let $u$ be as in Theorem~\ref{thm:riesz-gradient}.
        Suppose that for every compact set $K\Subset\Omega$,
        \begin{equation}\label{eq:riesz-uniform-data}
            \lim_{r\downarrow0}\sup_{x\in K}
            \mathbf I_\beta^{|\mu|}(x,r)=0.
        \end{equation}
        Then $u$ has a representative in $C^1_{\rm loc}(\Omega)$.
        In particular, this holds if $\mu=f\,\diff x$ and
        $f\in L^{Q,1}_{\rm loc}(\Omega)$.
    \end{corollary}

    \begin{proof}
        Fix $K\Subset\Omega$. Choose $r_0$ and $r_j$ as in the proof of
        Lemma~\ref{lem:sola-weak-gradient}, with $K\subset V\Subset\Omega$. By
        \eqref{eq:riesz-uniform-data} and the finiteness of $|\mu|(\Omega)$, the
        potential $\mathbf I_\beta^{|\mu|}(x,4r_0)$ is uniformly bounded on $K$.
        Arguing as in \eqref{eq:vanishing-mass-riesz}, we obtain
        \[
            \sup_{x\in K}D_\mu(x,2r_j)^m
            \le C\sup_{x\in K}\mathbf I_\beta^{|\mu|}(x,4r_j)\longrightarrow0.
        \]
        Write $e_j=\sup_{x\in K}\Psi_m(u;x,r_j)$. Choosing $\ell=0$ in the
        definition of the excess gives $e_0\le Cr_0^{-1-n/m}\|u\|_{L^m(\R^n)}$.
        By \eqref{eq:mean-one-step},
        \[
            e_{j+1}\le\tfrac12 e_j+C\sup_{x\in K}D_\mu(x,2r_j).
        \]
        Since the last term tends to zero, iteration gives $\sup_j e_j<\infty$.
        Taking the upper limit yields $\limsup_j e_j\le\tfrac12\limsup_j e_j$, so
        $e_j\to0$. We conclude from \eqref{eq:mollified-slope-local} that
        $\nabla u_{r_j}\to a_*$ uniformly on $K$.

        To prove uniform convergence of the mollifications of $u$, fix a ball
        $B\Subset\Omega$. For $w=u_{r_i}-u_{r_j}$, we average $w(x)-w(y)$ over
        $y\in B$ to obtain
        \[
            \|w\|_{L^\infty(B)}
            \le |(w)_B|+\operatorname{diam}(B)\|\nabla w\|_{L^\infty(B)}.
        \]
        Here we take $K=\overline B$ before choosing the radii. The first term
        tends to zero by local $L^1$ convergence. The second tends to zero by
        uniform convergence of the gradients. Thus the mollifications converge
        locally in $C^1$ to a representative of $u$ with gradient $a_*$.

        To verify \eqref{eq:riesz-uniform-data} for $f\in L^{Q,1}_{\rm loc}(\Omega)$,
        let $f^*$ denote the decreasing rearrangement of $f$ on $V$.
        For $r<\dist(K,\partial V)$, the rearrangement inequality for
        $\int_{B_t(x)}|f|\,\diff y$ and Tonelli's theorem give
        \begin{align*}
            \sup_{x\in K}\mathbf I_\beta^{|\mu|}(x,r)
            &\le\int_0^r t^{\beta-n}\int_0^{|B_t|}f^*(v)\,\diff v\,\frac{\diff t}{t}\\
            &=\int_0^{|B_r|}f^*(v)
                \int_{(v/|B_1|)^{1/n}}^r t^{\beta-n}\,\frac{\diff t}{t}\,\diff v
            \le C\int_0^{|B_r|} v^{1/Q}f^*(v)\,\frac{\diff v}{v}.
        \end{align*}
        The last integral tends to zero by the Lorentz space assumption. This
        proves \eqref{eq:riesz-uniform-data}.
    \end{proof}

    \subsection{Exponential integrability and differentiability}

    We prove a local estimate for the difference between the gradient
    and an arbitrary constant vector. We keep track of the constant in the
    exponent to obtain Theorem~\ref{thm:lorentz-exponential}\,\textup{(ii)}.

    \begin{proposition}[Local exponential estimate]\label{prop:local-exp}
        Let $u$ be as in Theorem~\ref{thm:riesz-gradient}, with
        $\mu=f\,\diff x$ and $f\in L^{Q,q}_{\rm loc}(\Omega)$,
        where $1<q\le\infty$. For $B_{5r}(x_0)\Subset\Omega$
        and an affine function $\ell$ with slope $a$, let
        \[
        S_r=\mathcal D_m(u-\ell;x_0,2r)
        +\|f\|_{L^{Q,q}(B_{5r}(x_0))}^{1/m}.
        \]
        If $S_r>0$, then
        \begin{equation}\label{eq:exp-gradient}
            \fint_{B_r(x_0)}
            \exp\left[
            c\left(\frac{|\nabla u-a|}{S_r}\right)^{mq'}
            \right]\diff x\le C,
        \end{equation}
        where $c>0$ and $C$ depend only on $n,p,s,q$.
        If $S_r=0$, then $\nabla u=a$ almost everywhere
        in $B_r(x_0)$.
    \end{proposition}

    \begin{proof}
        Let $B=B_r(x_0)$, $D=\mathcal D_m(u-\ell;x_0,2r)$ and
        \[
            g=|f|\mathbf 1_{B_{5r}(x_0)},\qquad
            \nu=g\,\diff x,\qquad N=\|g\|_{L^{Q,q}(\R^n)}.
        \]
        By \eqref{eq:local-affine-riesz},
        \[
            |\nabla u(y)-a|^m\le C\big[D^m+\mathbf I_\beta^\nu(y,4r)\big]
            \quad\text{for a.e. }y\in B.
        \]
        If $N=0$, then $|\nabla u-a|\le CD=CS_r$ almost everywhere on $B$. This
        proves \eqref{eq:exp-gradient} when $S_r>0$. We also obtain $\nabla u=a$
        almost everywhere on $B$ when $S_r=0$.

        Assume now that $N>0$. With $Q'=Q/(Q-1)$, we define
        \[
            G(X)=\frac{r^\beta g(x_0+rX)}{Q'N},\qquad
            I_\beta G(X)=\int_{\R^n}\frac{G(Y)}{|X-Y|^{n-\beta}}\,\diff Y.
        \]
        By Tonelli's theorem, the kernel multiplying $g(z)$ in the potential at
        $y$ is $\int_{|y-z|}^{4r}t^{\beta-n-1}\,\diff t$ when $|y-z|<4r$ and
        vanishes otherwise. Extending the upper limit to infinity and changing
        variables, we obtain
        \begin{equation}\label{eq:riesz-scaled-density}
            \mathbf I_\beta^\nu(x_0+rX,4r)
            \le\frac1{n-\beta}\int_{\R^n}
            \frac{g(z)}{|x_0+rX-z|^{n-\beta}}\,\diff z
            =\frac{Q'N}{n-\beta}I_\beta G(X).
        \end{equation}

        We next verify the normalization of $G$ in $L^{Q,q}$.
        Since $n/Q=\beta$, scaling the distribution function gives
        \[
            G^*(t)=\frac{r^\beta}{Q'N}g^*(r^nt),\qquad
            \|G\|_{L^{Q,q}(\R^n)}=\frac1{Q'} .
        \]
        The Lorentz norm in \cite{MartinezSpector2021} is defined in terms of
        $G^{**}(t)=t^{-1}\int_0^t G^*(v)\,\diff v$. By
        \cite[Proposition~2.3]{MartinezSpector2021},
        \[
            \|t^{1/Q}G^{**}(t)\|_{L^q((0,\infty),\diff t/t)}
            \le Q'\|G\|_{L^{Q,q}(\R^n)}=1,
        \]
        including the case $q=\infty$. Since
        $\supp G\subset\overline B_5\subset B_6$, we can apply
        \cite[Corollary~1.6]{MartinezSpector2021} on $B_6$ with dimension
        parameter $n$. We obtain
        \[
            \fint_{B_1}\exp\big(c_1|I_\beta G|^{q'}\big)\,\diff X\le C .
        \]
        Here Lebesgue measure is bounded by a constant times the
        $n$-dimensional Hausdorff content. We absorb the kernel constant into
        $c_1$. The constants are independent of $r$. Combining
        \eqref{eq:local-affine-riesz} with \eqref{eq:riesz-scaled-density}, we obtain
        \[
            |\nabla u(x_0+rX)-a|^{mq'}
            \le C_0\big[D^{mq'}+N^{q'}|I_\beta G(X)|^{q'}\big]
            \quad\text{for a.e. }X\in B_1.
        \]
        Since $S_r=D+N^{1/m}$, dividing both sides by $S_r^{mq'}$ gives an upper
        bound of $C_0(1+|I_\beta G|^{q'})$. We choose $cC_0\le c_1$ and change
        variables back to $B$ to obtain \eqref{eq:exp-gradient}.

        To prove Theorem~\ref{thm:lorentz-exponential}\,\textup{(ii)}, take
        $\ell=0$ and apply the exponential estimate for the potential before
        dividing by $S_r^{mq'}$. This gives
        \[
            \fint_B\exp(c_0|\nabla u|^{mq'})\,\diff y
            \le C\exp(c_0C_0D^{mq'})
            \qquad\text{if }c_0C_0N^{q'}\le c_1.
        \]
        Let $K\Subset V\Subset\Omega$ with $K$ compact and $V$ open.
        For $q<\infty$ and $B_{5r}(x_0)\subset V$,
        \[
            N^q\le\int_0^{|B_{5r}|}\big[t^{1/Q}f^*(t)\big]^q\,\frac{\diff t}{t}
            \longrightarrow0\qquad(r\downarrow0),
        \]
        where $f^*$ denotes the decreasing rearrangement on $V$. For any $c_0>0$ we can thus choose $r$ small enough for the estimate
        to hold at every $x_0\in K$. A finite covering suffices since $D$ is finite
        on each ball. If $q=\infty$, the bound $N\le\|f\|_{L^{Q,\infty}(V)}$
        gives the same conclusion for small $c_0>0$.
    \end{proof}

    A local growth bound on the measure also gives the exponential
    estimate with $q'=1$. At a point of finite potential this allows
    us to use Morrey's inequality even when $sp\le n$.

    \begin{corollary}[Pointwise differentiability under critical
        measure growth]\label{cor:riesz-weak-lorentz}
        Let $u$ be as in Theorem~\ref{thm:riesz-gradient}.
        Suppose that for some neighborhood $U\Subset\Omega$ of $x_0$,
        \begin{equation}\label{eq:critical-morrey-measure}
            M:=\sup_{B_t(y)\subset U}
            \frac{|\mu|(B_t(y))}{t^{n-\beta}}<\infty.
        \end{equation}
        Then $u$ has a continuous representative in $U$.
        For $B_{5r}(x)\Subset U$ and an affine function $\ell$
        with slope $a$, let
        \[
        S_r=\mathcal D_m(u-\ell;x,2r)+M^{1/m}.
        \]
        If $S_r>0$, then \eqref{eq:exp-gradient} holds on
        $B_r(x)$ with $q'=1$ and constants depending only on
        $n,p,s$. If $S_r=0$, then $\nabla u=a$ almost everywhere
        in $B_r(x)$.

        If the Riesz potential is finite at $x_0$, then
        \eqref{eq:riesz-lebesgue} holds for every $1\le k<\infty$
        and the representative is Fr\'echet differentiable there.
        Its derivative $a_*$ satisfies \eqref{eq:riesz-gradient-bound}.
        In particular, \eqref{eq:critical-morrey-measure} holds for
        $\mu=f\,\diff x$ with $f\in L^{Q,\infty}(U)$.
    \end{corollary}

    At $x_0$, the moment estimate below involves the normalized mass
    $r^{\beta-n}|\mu|(B_{5r}(x_0))$. By \eqref{eq:vanishing-mass-riesz}, this
    quantity tends to zero as $r\downarrow0$ whenever the Riesz potential is
    finite at $x_0$.

    \begin{proof}
        Let $B_{5r}(x)\Subset U$, $B=B_r(x)$ and $\nu=|\mu|\llcorner B_{5r}(x)$.
        We first estimate the moments of the Riesz potential on $B$.
        For $y\in B$ and $0<t\le4r$, write
        \[
            F_t(y)=t^{\beta-n}\nu(B_t(y)),\qquad
            P(y)=\mathbf I_\beta^\nu(y,4r)=\int_0^{4r} F_t(y)\,\frac{\diff t}{t}.
        \]
        By \eqref{eq:critical-morrey-measure} and Tonelli's theorem,
        \[
            0\le F_t\le M,\qquad
            \fint_B F_t\,\diff y
            =\frac{t^{\beta-n}}{|B|}\int |B\cap B_t(z)|\,\diff\nu(z)
            \le \frac{t^\beta}{r^n}|\mu|(B_{5r}(x)).
        \]
        If $M=0$, then $P=0$. Otherwise, for any $1\le h<\infty$, Minkowski's
        integral inequality and the bound $F_t^h\le M^{h-1}F_t$ give
        \begin{align*}
            \left(\fint_B P^h\,\diff y\right)^{1/h}
            &\le\int_0^{4r}\left(\fint_B F_t^h\,\diff y\right)^{1/h}
                \frac{\diff t}{t}\\
            &\le M^{1-1/h}\left(\frac{|\mu|(B_{5r}(x))}{r^n}\right)^{1/h}
                \int_0^{4r} t^{\beta/h}\,\frac{\diff t}{t}\\
            &=\frac{h}{\beta}M^{1-1/h}
                \left(\frac{4^\beta|\mu|(B_{5r}(x))}{r^{n-\beta}}\right)^{1/h}.
        \end{align*}
        For $k=mh$, the normalized $L^k$ norm of $P^{1/m}$ equals the $m$th root
        of the left hand side. We therefore take the normalized $L^k$ norm in
        \eqref{eq:local-affine-riesz} to obtain
        \begin{equation}\label{eq:morrey-gradient-moments}
            \left(\fint_B|\nabla u-a|^k\,\diff y\right)^{1/k}
            \le C\mathcal D_m(u-\ell;x,2r)
            +C k^{1/m} M^{1/m-1/k}
            \left(\frac{|\mu|(B_{5r}(x))}{r^{n-\beta}}\right)^{1/k},
        \end{equation}
        where $C$ is independent of $k\ge m$. We interpret the last term as zero
        when $M=0$.

        For the exponential estimate, we take $k=mj$ with $j\ge1$ in
        \eqref{eq:morrey-gradient-moments}. Using $|\mu|(B_{5r}(x))\le M(5r)^{n-\beta}$,
        we obtain
        \[
            \fint_B|\nabla u-a|^{mj}\,\diff y\le (Cj)^j S_r^{mj}.
        \]
        If $S_r=0$, then $\nabla u=a$ almost everywhere on $B$. Otherwise, we
        expand the exponential in a series and apply monotone convergence. Using
        $j!\ge(j/e)^j$, we obtain
        \[
            \fint_B\exp\left[c\left(\frac{|\nabla u-a|}{S_r}\right)^m\right]\diff y
            \le 1+\sum_{j\ge1}\frac{(cCj)^j}{j!}
            \le 1+\sum_{j\ge1}(cCe)^j\le2
        \]
        for $cCe\le1/2$. This proves \eqref{eq:exp-gradient} with $q'=1$.
        Taking $\ell=0$ gives $\nabla u\in L^k_{\rm loc}(U)$ for every finite
        $k\ge1$. Morrey's inequality then gives a continuous representative of
        $u$.

        Suppose now that the Riesz potential is finite at $x_0$.
        To prove differentiability there, we return to
        \eqref{eq:morrey-gradient-moments} with $x=x_0$ and $\ell=\ell_*$.
        The first term tends to zero by \eqref{eq:riesz-mean-expansion} and
        \eqref{eq:riesz-tail-expansion}. For each fixed $k\ge m$, the second term
        also tends to zero because
        \[
            r^{\beta-n}|\mu|(B_{5r}(x_0))
            =5^{n-\beta}D_\mu(x_0,5r)^m\longrightarrow0
        \]
        by \eqref{eq:vanishing-mass-riesz}. This proves \eqref{eq:riesz-lebesgue}
        for $k\ge m$. The case $1\le k<m$ follows by H\"older's inequality.
        Choosing $k>\max\{m,n\}$ in \eqref{eq:morrey-affine-transfer}, we obtain
        Fr\'echet differentiability with derivative $a_*$. This derivative
        satisfies \eqref{eq:slope-first-bound}.

        Finally, if $\mu=f\,\diff x$ with $f\in L^{Q,\infty}(U)$, then
        \[
            |\mu|(B_t(y))\le \int_0^{|B_t|} f^*(v)\,\diff v
            \le Q' |B_t|^{1-1/Q}\|f\|_{L^{Q,\infty}(U)}
            \qquad(B_t(y)\subset U).
        \]
        This proves \eqref{eq:critical-morrey-measure} since $n/Q=\beta$.
    \end{proof}

 We next estimate the Hausdorff dimension of the set
 where the Riesz potential is infinite.

    \begin{corollary}\label{cor:lorentz-all-moments}
        Under the assumptions of Theorem~\ref{thm:lorentz-exponential} with $1<q\le\infty$,
        $u$ has a continuous representative in $\Omega$. The set
        \[
            E:=\{x\in\Omega:\mathbf I_\beta^{|\mu|}(x,1)=\infty\}
        \]
        has Hausdorff dimension at most zero. At every $x_0\in\Omega\setminus E$,
        \eqref{eq:riesz-lebesgue} holds for every $1\le k<\infty$, and this
        representative is Fr\'echet differentiable at $x_0$ with derivative $a_*$.
    \end{corollary}

    \begin{proof}
        The embedding $L^{Q,q}\subset L^{Q,\infty}$ and
        Corollary~\ref{cor:riesz-weak-lorentz} give the assertions at points of
        finite potential. The local representatives agree on overlaps by continuity.

        To estimate $E$, fix $B_{5r}(x_0)\Subset\Omega$ and let
        $G,N,\nu$ be as in the proof of Proposition~\ref{prop:local-exp}.
        Since $|\mu|(\Omega)<\infty$, the divergence set is independent
        of the truncation radius. For $y\in B_r(x_0)$ we have
        $B_{4r}(y)\subset B_{5r}(x_0)$, so $y\in E$ if and only if
        $\mathbf I_\beta^\nu(y,4r)=\infty$. We may assume $N>0$,
        since otherwise $E\cap B_r(x_0)$ is empty.

        For $0<d\le n$, let $\mathcal H^d_\infty$ denote the $d$-dimensional
        Hausdorff content. By \eqref{eq:riesz-scaled-density}, the scaling of
        Hausdorff content and \cite[Theorem~1.5]{MartinezSpector2021} applied on
        $B_6$, we obtain
        \begin{align*}
            \mathcal H^d_\infty\big(\{y\in B_r(x_0):
            \mathbf I_\beta^\nu(y,4r)>\lambda N\}\big)
            &\le r^d\mathcal H^d_\infty\big(\{X\in B_1:I_\beta G(X)>c\lambda\}\big)\\
            &\le C_d r^d\exp(-c_d\lambda^{q'})
            \qquad(\lambda>0).
        \end{align*}
        Letting $\lambda\to\infty$ gives zero $d$-dimensional content for the
        divergence set, hence zero $\mathcal H^d$ measure. Indeed,
        $\sum_i r_i^d<\varepsilon$ forces each radius to be less than
        $\varepsilon^{1/d}$. A countable covering of $\Omega$ completes the proof.
    \end{proof}

    \subsection{Sharpness of the Lorentz index and the exponential power}\label{subsec:sharpness}

    We construct two examples to prove sharpness in
    Theorem~\ref{thm:lorentz-exponential}. In the first the slope
    oscillates near the origin. In the second it grows without bound.

    \begin{proposition}\label{prop:lorentz-critical-index}
        For the problem \eqref{eq:main} in $B_1$ with $\mu=f\,\diff x$,
        the following assertions hold.
        \begin{enumerate}[\rm(i)]
            \item There exists a signed density
            \[
                f\in\bigcap_{1<q\le\infty} L^{Q,q}(B_1)
            \]
            such that the energy solution is a Lipschitz SOLA
            that is not differentiable at the origin.
            \item For each $1<q\le\infty$ there is a signed density
            $f\in L^{Q,q}(B_1)$ such that the energy solution is a
            SOLA and satisfies
            \begin{equation}\label{eq:exp-gradient-sharp}
                \int_{B_\rho}\exp(c_0|\nabla u|^\sigma)\,\diff x
                =\infty
                \qquad(\sigma>mq',\ c_0>0,\ 0<\rho<1).
            \end{equation}
            For $q=\infty$, the integral also diverges at $\sigma=m$
            for all sufficiently large $c_0$.
        \end{enumerate}
    \end{proposition}

    We first show that the energy solutions in this and the next
    subsection are SOLA. Suppose that $f\in L^t(B_1)$ for some
    $1<t<\infty$ such that
    \[
        W^{s,p}_0(B_1)\hookrightarrow L^{t'}(B_1),\qquad t'=t/(t-1).
    \]
    The functional $\mathscr E(v)-\int_{B_1}fv\,\diff x$ is coercive and
    strictly convex on $W^{s,p}_0(B_1)$. As in
    Section~\ref{sec:harmonic-replacement}, it has a unique minimizer $u$,
    which is the energy solution with zero exterior values.

    Extend $f$ by zero and let $f_i$ be its standard mollifications. Denote the
    corresponding energy solutions by $u_i$. Let $w_i=u_i-u$. Testing the
    difference of the equations with $w_i$ and applying \eqref{eq:pcoercive}, we
    obtain
    \[
        c[w_i]_{W^{s,p}(\R^n)}^p
        \le \int_{B_1}(f_i-f)w_i\,\diff x
        \le C_t\|f_i-f\|_{L^t(B_1)}[w_i]_{W^{s,p}(\R^n)}.
    \]
    The last inequality follows from the embedding and
    Lemma~\ref{lem:fractional-poincare}. Hence $u_i\to u$ in $W^{s,p}(\R^n)$.
    Passing to a subsequence gives \eqref{eq:sola-convergence} with exponent $m$.
    The convergence of $f_i$ in $L^1(\R^n)$ implies
    \eqref{eq:sola-measure-control}. The Sobolev condition in
    Definition~\ref{def:sola} holds with $q=m$ for every $0<h<s$.
    Indeed, H\"older's inequality with exponents $p/m$ and $p$ gives
    \[
        [u]_{W^{h,m}(B_1)}^m
        \le [u]_{W^{s,p}(B_1)}^m
        \left(\iint_{B_1\times B_1}
        |x-y|^{-n+pm(s-h)}\,\diff x\diff y\right)^{1/p}<\infty .
    \]

    \begin{proof}[Proof of Proposition~\ref{prop:lorentz-critical-index}]     The two examples differ only in the choice of a radial
    	factor. The main point is to show that the resulting
    	datum $f=(-\Delta_p)^s u$ has the required Lorentz
    	integrability.
      
        \emph{Step 1. Construction of the solutions.}
        In both cases we set
        \[
            u(x)=\chi(x)x_1 b(L(|x|)),\qquad L(t)=\log(e^2/t),\quad 0<t<1,
        \]
        where $\chi\in C_c^\infty(B_{1/2})$ is radial and equals one on $B_{1/4}$.
        We take $u(0)=0$ and $u=0$ outside $B_1$. The two choices of $b$
        and the corresponding bounds $A$ are
        \[
            \begin{array}{lll}
            \mathrm{(i)} & b(T)=\sin(\log T), & A(T)=1,\\[2pt]
            \mathrm{(ii)} & b(T)=A(T), &
            A(T)=T^{1/(mq')}(1+\log T)^{-\delta/m},
            \end{array}
            \qquad
            \delta=\begin{cases}1 &\text{if }q<\infty,\\0 &\text{if }q=\infty.\end{cases}
        \]
        In case (ii), fix $1<q\le\infty$. The function
        \[
            \frac{T A'(T)}{A(T)}
            =\frac1{mq'}-\frac{\delta}{m(1+\log T)}
        \]
        and its derivative multiplied by $T$ are bounded. Thus for $T\ge2$
        \[
            |b(T)|\le A(T),\qquad
            T|b'(T)|+T^2|b''(T)|\le C A(T).
        \]
        Moreover, $A(T)/T$ is decreasing and $A(S)\le C A(T)$ whenever
        $T/3\le S\le 2T$ and $S\ge2$. Here $C$ may depend on $q$ and $\chi$. Near
        the origin we write $r=|x|$ and $T=L(r)$. Then
        \[
            \nabla u(x)=b(T)e_1-b'(T)\frac{x_1x}{r^2},
            \qquad |D^2u(x)|\le C\frac{A(T)}{rT}.
        \]
        For each $1\le k<\infty$, the change of variables $r=e^{2-T}$ gives
        \[
            \int_0^{1/4} A(L(r))^k r^{n-1}\,\diff r
            =e^{2n}\int_{L(1/4)}^\infty A(T)^k e^{-nT}\,\diff T<\infty .
        \]
        Integrating by parts on $B_1\setminus B_\varepsilon$ gives an inner
        boundary term of size $O(\varepsilon^n A(L(\varepsilon)))=o(1)$. Thus
        the formula for $\nabla u$ gives the weak gradient and
        $u\in W^{1,p}(\R^n)\cap W^{s,p}_0(B_1)$.

        \emph{Step 2. Uniform bounds for the truncated integrals.}
        Let $f_\varepsilon$ denote the fractional $p$-Laplacian of $u$ with the
        integral restricted to $|x-y|>\varepsilon$. Writing $z=y-x$, we claim that
        \begin{equation}\label{eq:exp-example-density}
            |f_\varepsilon(x)|
            =\left|2\int_{|z|>\varepsilon}
            \frac{J_p(u(x)-u(x+z))}{|z|^{n+sp}}\,\diff z\right|
            \le C\left(1+r^{-\beta}\frac{A(T)^m}{T}\right)
        \end{equation}
        for $0<r<1$, uniformly in $\varepsilon$. Since $u$ is bounded and
        smooth away from the origin, we may assume $r+\sqrt r<1/4$ and
        $\sqrt r\ge 2r$. We split the integral at $r/2$ and $\sqrt r$.
        In the first two regions we subtract the contribution of an affine
        function. Indeed, by oddness, for $0<d<D$ and any vector $\xi$,
        \[
            \int_{d<|z|<D}\frac{J_p(\xi\cdot z)}{|z|^{n+sp}}\,\diff z=0.
        \]
        The same cancellation holds on the truncated annulus.
        For $a=u(x)-u(x+z)$, we use
        \[
            |J_p(a)-J_p(\xi\cdot z)|
            \le C(|a|+|\xi\cdot z|)^{m-1}|a-\xi\cdot z| .
        \]

        For $|z|<r/2$, take $\xi=-\nabla u(x)$. Every point on the segment from
        $x$ to $x+z$ lies at a distance between $r/2$ and $3r/2$ from the origin.
        Taylor's formula and the derivative bounds in Step 1 give
        \[
            |a|+|\xi\cdot z|\le CA(T)|z|,\qquad
            |a-\xi\cdot z|\le C\frac{A(T)}{rT}|z|^2.
        \]
        Integrating $|J_p(a)-J_p(\xi\cdot z)|$ against $|z|^{-n-sp}\,\diff z$ over
        $\varepsilon<|z|<r/2$ and using $m+1=p$, we obtain the bound
        \[
            C\frac{A(T)^m}{rT}\int_0^{r/2} t^{p-sp}\,\frac{\diff t}{t}
            \le C r^{-\beta}\frac{A(T)^m}{T},
        \]
        where $p-sp=1-\beta>0$.

        For $r/2\le t=|z|\le\sqrt r$, take $\xi=-b(T)e_1$. Write $y=x+z$. If $y=0$,
        then $a-\xi\cdot z=0$ since $u(0)=0$. For $y\ne0$, let $S=L(|y|)$. To avoid
        a Taylor estimate near the origin, we use the identity
        \[
            a-\xi\cdot z=x_1b(T)-y_1b(S)+z_1b(T)=y_1[b(T)-b(S)].
        \]
        If $0<|y|\le r$, then $S\ge T$. Since $A(\tau)/\tau$ is decreasing,
        integrating the bound for $|b'|$ over $[T,S]$ gives
        \[
            |y|\,|b(T)-b(S)|\le C\frac{A(T)}T |y|\log(r/|y|)
            \le Cr\frac{A(T)}T.
        \]
        If $r<|y|\le3t$, then $T/3\le S<T$
        for small $r$. Integrating the derivative bound from $S$ to $T$ gives
        \[
            |y|\,|b(T)-b(S)|
            \le Ct\frac{A(T)}T(1+\log^+(t/r)).
        \]
        Since $r\le2t$ and $\log^+(t/r)\le\frac12\log(1/r)$, these bounds give
        \[
            |a-\xi\cdot z|\le C t\frac{A(T)}T(1+\log^+(t/r)),
            \qquad |a|+|\xi\cdot z|\le Ct A(T).
        \]
        The contribution from this annulus is therefore at most
        \[
            C\frac{A(T)^m}{T}\int_{r/2}^{\sqrt r}
            t^{-1-\beta}(1+\log^+(t/r))\,\diff t
            \le C r^{-\beta}\frac{A(T)^m}T,
        \]
        where we use
        $\int_{1/2}^\infty \tau^{-1-\beta}(1+\log^+\tau)\,\diff\tau<\infty$ after
        the substitution $t=r\tau$.

        Finally, for $|z|\ge\sqrt r$, we have $|u(x)-u(x+z)|\le C A(T)|z|$.
        Indeed, $|x+z|\ge r$ for small $r$, and
        $\sup_{2\le S\le T}A(S)\le C A(T)$. The contribution of this region is
        therefore at most
        \[
            C A(T)^m\int_{\sqrt r}^\infty t^{m-sp}\,\frac{\diff t}{t}
            \le C A(T)^m r^{-\beta/2}
            \le C r^{-\beta}A(T)^m/T ,
        \]
        where we used $\sup_{0<r<1}r^{\beta/2}L(r)<\infty$.
        This proves \eqref{eq:exp-example-density}.

        \emph{Step 3. Identification of the datum.}
        Step 2 gives absolute convergence after subtraction of the affine term.
        Thus $f(x)=\lim_{\varepsilon\downarrow0}f_\varepsilon(x)$ exists for
        $x\in B_1\setminus\{0\}$. Since $A(T)^m/T$ is bounded and $p'<2<Q=n/\beta$,
        \eqref{eq:exp-example-density} gives a majorant in $L^{p'}(B_1)$.
        By symmetry, for $\varphi\in C_c^\infty(B_1)$,
        \[
            \int_{B_1} f_\varepsilon\varphi\,\diff x
            =\iint_{|x-y|>\varepsilon}
            \frac{J_p(\delta u)\delta\varphi}{|x-y|^{n+sp}}\,\diff x\diff y .
        \]
        The left side tends to $\int_{B_1} f\varphi\,\diff x$ by dominated convergence.
        On the right, H\"older's inequality gives
        \[
            \iint_{\R^n\times\R^n}
            \frac{|J_p(\delta u)\delta\varphi|}{|x-y|^{n+sp}}\,\diff x\diff y
            \le [u]_{W^{s,p}(\R^n)}^m[\varphi]_{W^{s,p}(\R^n)}<\infty.
        \]
        Thus $u$ solves \eqref{eq:main} with datum $f\,\diff x$ and no point mass
        at the origin. The approximation above with $t=p'$ shows that $u$ is
        a SOLA. Reflection across $\{x_1=0\}$ changes the sign of $u$ and hence
        of $f$. By uniqueness for the homogeneous problem, $f$ is nonzero.

        \emph{Step 4. Lorentz integrability and sharpness.}
        To estimate $f^*$, set $h(r)=r^{-\beta} A(L(r))^m/L(r)$. Then
        \[
            \frac{\diff}{\diff T}\log h(e^{2-T})
            =\beta+m\frac{A'(T)}{A(T)}-\frac1T
            =\beta+O(1/T)>0
        \]
        for large $T$. Thus $h$ decreases in $r$ near zero and diverges as
        $r\downarrow0$. Since $f$ is bounded away from the origin, for small
        $v>0$ and $r_v=(v/|B_1|)^{1/n}$, \eqref{eq:exp-example-density}
        gives $|f|\le C h(r_v)$ outside $B_{r_v}$. Hence
        \[
            v^{1/Q}f^*(v)\le C v^{1/Q}h(r_v)
            \le C\frac{A(T_v)^m}{T_v},\qquad T_v=\log(e/v).
        \]
        Here $n/Q=\beta$ and $L(r_v)=T_v/n+O(1)$, so $A(L(r_v))\asymp A(T_v)$.

        In case (i), the bound $C/T_v$ places $f$ in $L^{Q,q}(B_1)$ for all
        $q>1$, including $q=\infty$. For finite $q$ we use the convergence of
        $\int^{\infty}T^{-q}\,\diff T$. By Step 1, $u$ is Lipschitz, yet
        $u(te_1)/t=\sin(\log L(t))$ has no limit as $t\downarrow0$. This proves
        part~\textup{(i)}.

        In case (ii), the upper bound is $C T_v^{-1/q}(1+\log T_v)^{-\delta}$.
        For finite $q$, its $q$th power is integrable with respect to $\diff v/v$
        near zero, since $\int_2^\infty T^{-1}(1+\log T)^{-q}\,\diff T<\infty$.
        For $q=\infty$, the bound is uniform. Thus $f\in L^{Q,q}(B_1)$. Since
        $|b'(T)|\le C A(T)/T$, the gradient formula in Step 1 gives
        $|\nabla u(x)|\ge A(T)/2$ near the origin. For every $\sigma>mq'$,
        \[
            \frac{A(T)^\sigma}{T}
            =T^{\sigma/(mq')-1}(1+\log T)^{-\delta\sigma/m}
            \longrightarrow\infty .
        \]
        For $0<\rho<1$, choose $T_0$ so that $e^{2-T_0}<\rho$ and the gradient
        bound holds for $T>T_0$. For any $c_0>0$, the integral in \eqref{eq:exp-gradient-sharp}
        is bounded below in polar coordinates by a positive multiple of
        \[
            \int_{T_0}^\infty
            \exp\big(c_0\,2^{-\sigma}A(T)^\sigma-nT\big)\,\diff T=\infty .
        \]
        For $q=\infty$, we have $A(T)^m=T$, so divergence holds for
        $\sigma=m$ and $c_0>2^m n$.
    \end{proof}

    \begin{proof}[Proof of Theorem~\ref{thm:lorentz-exponential}]
        Corollary~\ref{cor:riesz-continuity} gives \textup{(i)}.
        For \textup{(ii)}, see the end of the proof of
        Proposition~\ref{prop:local-exp}. Both sharpness assertions
        follow from Proposition~\ref{prop:lorentz-critical-index}.
    \end{proof}

    \subsection{Sharpness of the condition \texorpdfstring{$sp>n$}{sp > n} for differentiability}

    We return to the differentiability assertion in Theorem~\ref{thm:riesz-gradient}.
    By Corollary~\ref{cor:lorentz-all-moments}, data in $L^{Q,\infty}_{\rm loc}$
    ensure differentiability wherever the Riesz potential is finite.
    When $sp\le n$, this conclusion may fail even for nonnegative data
    in every $L^q(B_1)$, $1\le q<Q$.

    \begin{proposition}\label{prop:riesz-spikes}
        Assume \eqref{eq:gradient-parameter-range} and $sp\le n$. There exists a nonnegative function
        \[
        f\in\bigcap_{1\le q<n/\beta}L^q(B_1)
        \]
        such that the energy solution $u$ of \eqref{eq:main}
        in $B_1$ with $\mu=f\,\diff x$ is a SOLA and admits
        a continuous representative that is not Fr\'echet
        differentiable at the origin, although
        \[
        \mathbf I_\beta^{f\,\diff x}(0,1)<\infty,
        \qquad
        \Wpot_{\gamma,p}^{f\,\diff x}(0,1)<\infty.
        \]
    \end{proposition}

    Nevertheless, by Theorem~\ref{thm:riesz-gradient}, the origin is
    an $L^k$ Lebesgue point of $\nabla u$ for every $1\le k<q_\star$.

    \begin{proof}[Proof of Proposition~\ref{prop:riesz-spikes}]
        We concentrate the datum on pairs of balls approaching the origin.
        The Wolff potential of order $s$ at their centers gives a lower
        bound for the oscillation of $u$.

        \emph{Step 1. Construction of the datum and finiteness of the potentials.}
        For $j\ge2$, let
        \[
            r_j=e^{-j^3},\qquad x_j=r_je_1,\qquad
            \varepsilon_j=r_je^{-j^2},\qquad
            M_j=\begin{cases}
                r_j^m\varepsilon_j^{n-sp},&sp<n,\\
                (r_j/j^2)^m,&sp=n.
            \end{cases}
        \]
        We distribute mass $M_j$ uniformly on each of the balls
        $B_{\varepsilon_j}(\pm x_j)$ by setting
        \[
            f_j=\frac{M_j}{|B_{\varepsilon_j}|}
            \big(\mathbf 1_{B_{\varepsilon_j}(x_j)}
            +\mathbf 1_{B_{\varepsilon_j}(-x_j)}\big),
            \qquad f=\sum_{j\ge2} f_j,\qquad \mu=f\,\diff x.
        \]
        Since $M_j\le r_j^m\varepsilon_j^{n-sp}$ in both cases, we obtain for
        every $1\le q<Q$
        \begin{align*}
            \|f_j\|_{L^q(B_1)}
            &\le C M_j\varepsilon_j^{n/q-n}
              \le C r_j^{n/q-\beta}\exp\big((sp-n/q)j^2\big)\\
            &= C\exp\big(-(n/q-\beta)j^3+(sp-n/q)j^2\big).
        \end{align*}
        Since $n/q>\beta$, the norms are summable. Thus $f\in L^q(B_1)$ for every
        $1\le q<Q$.

        Each $f_j$ has total mass $2M_j$ and vanishes in $B_{r_j/2}$
        since $\varepsilon_j<r_j/2$. Hence
        \[
            \mu(B_t)=\sum_{j\ge2}\int_{B_t} f_j\,\diff x
            \le 2\sum_{\substack{j\ge2\\ r_j<2t}} M_j,
            \qquad 0<t<1.
        \]
        Let $D=n-\beta=n-sp+m$. By subadditivity of $t\mapsto t^{1/m}$
        and Tonelli's theorem,
        \[
            \Wpot_{\gamma,p}^{\mu}(0,1)
            \le \sum_{j\ge2}\int_{r_j/2}^1
                \left(\frac{2M_j}{t^D}\right)^{1/m}\,\frac{\diff t}{t}
            \le C\sum_{j\ge2}\left(\frac{M_j}{r_j^D}\right)^{1/m}.
        \]
        For the Riesz potential, we similarly obtain
        \[
            \mathbf I_\beta^{\mu}(0,1)
            \le \sum_{j\ge2}\int_{r_j/2}^1
                \frac{2M_j}{t^D}\,\frac{\diff t}{t}
            \le C\sum_{j\ge2}\frac{M_j}{r_j^D}.
        \]
        Both series converge since
        \[
            \left(\frac{M_j}{r_j^D}\right)^{1/m}
            =\begin{cases}
                (\varepsilon_j/r_j)^{(n-sp)/m}=e^{-(n-sp)j^2/m},&sp<n,\\
                j^{-2},&sp=n .
            \end{cases}
        \]

        \emph{Step 2. Continuity of $u$ and a lower bound for $\Wpot_{s,p}^\mu$.}
        Since $\beta<1$, we may take $q=n$ in Step 1 to obtain $f\in L^n(B_1)$.
        As $n/(n-1)\le2<p$, we have
        \[
            W_0^{s,p}(B_1)\hookrightarrow L^p(B_1)
            \hookrightarrow L^{n/(n-1)}(B_1).
        \]
        The approximation argument in Section~\ref{subsec:sharpness} with
        $t=n$ therefore shows that the energy solution $u$ is a SOLA.

        For $y\in\R^n$ and $\rho>0$, H\"older's inequality gives
        $\mu(B_\rho(y))\le C\|f\|_{L^n(B_1)}\rho^{n-1}$. Thus
        \[
            W(y,t):=\Wpot_{s,p}^\mu(y,t)
            =\int_0^t\left(\frac{\mu(B_\rho(y))}{\rho^{n-sp}}\right)^{1/m}
              \frac{\diff\rho}{\rho}
            \le C\|f\|_{L^n(B_1)}^{1/m}t^{(sp-1)/m}.
        \]
        Since $sp>1$, $W(y,t)\to0$ uniformly in $y$ as $t\downarrow0$.
        By \cite[Theorem~1.5]{KuusiMingioneSire2015}, $u$ has a continuous
        representative in $B_1$. The symmetry of $f$ and uniqueness of the
        energy solution imply that this representative is even.

        Since $\mu(B_\rho(x_j))\ge M_j$ for $\rho\ge\varepsilon_j$, integration
        over $[\varepsilon_j,2\varepsilon_j]\subset(0,r_j)$ gives, for $sp<n$,
        \[
            W(x_j,r_j)\ge c\left(\frac{M_j}
            {\varepsilon_j^{n-sp}}\right)^{1/m}=c r_j.
        \]
        For $sp=n$, we integrate over $[\varepsilon_j,r_j]$ to obtain
        \[
            W(x_j,r_j)\ge M_j^{1/m}\log\frac{r_j}{\varepsilon_j}
            =\frac{r_j}{j^2}\,j^2=r_j.
        \]

        \emph{Step 3. Failure of differentiability at the origin.}
        We use Step 2 to rule out $\osc_{B_{3r_j}}u=o(r_j)$.
        By Step 1, Proposition~\ref{prop:affine-limit} applies at the origin.
        Since $u$ is even, both $\ell_*(x)$ and $\ell_*(-x)$ satisfy
        \eqref{eq:riesz-mean-expansion}. Thus $a_*=0$ by uniqueness and
        $b_*=u(0)$ by continuity. By \eqref{eq:riesz-tail-expansion},
        \[
            \Tail_{m,sp}(u-u(0);0,r_j)=o(r_j).
        \]
        Let $c_j=\inf_{B_{2r_j}(x_j)}u$ and $w_j=u-c_j$. Since
        $0\in B_{2r_j}(x_j)$, we have $c_j\le u(0)$ and thus
        $(w_j)_-\le |u-u(0)|$. For $|z-x_j|\ge2r_j$, we have
        $r_j\le |z|\le 3|z-x_j|/2$. It follows that
        \[
            \Tail_{m,sp}((w_j)_-;x_j,2r_j)^m
            \le C r_j^{sp}\int_{\R^n\setminus B_{r_j}}
                 \frac{|u(z)-u(0)|^m}{|z|^{n+sp}}\,\diff z
              =o(r_j^m).
        \]

        As $\delta w_j=\delta u$ and $f\ge0$, $w_j$ is a nonnegative continuous
        weak supersolution in $B_{2r_j}(x_j)$, hence superharmonic by
        \cite[Theorem~2.10(i)]{KimLeeLee2025}. For $G(t)=t^p$ and $k\equiv1$,
        its Riesz measure there is $p\mu$. Since $g(t)=G'(t)=pt^m$,
        $\Wpot_{s,G}^{p\mu}=\Wpot_{s,p}^{\mu}$ and $\Tail_g=\Tail_{m,sp}$.
        Applying \cite[Theorem~1.3]{KimLeeLee2025} with $R=2r_j$ and using
        Step 2 and the tail bound, we obtain
        \[
            c r_j\le W(x_j,r_j)
            \le C\big[w_j(x_j)+\Tail_{m,sp}((w_j)_-;x_j,2r_j)\big]
            \le C\osc_{B_{3r_j}}u+o(r_j),
        \]
        since $B_{2r_j}(x_j)\subset B_{3r_j}$. Differentiability at zero and
        evenness would imply $\sup_{B_{3r_j}}|u-u(0)|=o(r_j)$, a contradiction.
    \end{proof}

    \subsection*{Acknowledgments}
    This work was supported by the National Natural Science Foundation of China (No. 12471128).

    \subsection*{Conflict of interest}
    The authors declare that there is no conflict of interest.

    \subsection*{Data availability}
    Data sharing is not applicable to this article because no datasets were
    generated or analyzed during the current study.

    \subsection*{AI disclosure}
    The authors used ChatGPT to help check the literature, improve the
    exposition, and develop and refine the proofs. The authors take full responsibility for the mathematical
    content and its verification.

\providecommand{\bysame}{\leavevmode\hbox to3em{\hrulefill}\thinspace}
\providecommand{\MR}{\relax\ifhmode\unskip\space\fi MR }
\providecommand{\MRhref}[2]{%
  \href{http://www.ams.org/mathscinet-getitem?mr=#1}{#2}
}
\providecommand{\href}[2]{#2}
\makeatletter
\let\@biblabel\@defaultbiblabelstyle
\makeatother

\end{document}